\documentclass[11pt]{article}

\usepackage[utf8]{inputenc}

\usepackage{
amsmath,amssymb,amsfonts,amsthm}
\usepackage{bm}
\usepackage{colonequals}
\usepackage{comment}
\usepackage{epsfig} \usepackage{latexsym,nicefrac,bbm}
\usepackage
{xspace}
\usepackage{color,fancybox,graphicx,subfigure,fullpage}
\usepackage[top=1.25in, bottom=1.25in, left=1in, right=1in]{geometry}
\usepackage{tabularx}
\usepackage{hyperref}
\usepackage{cleveref}
\usepackage[boxruled,linesnumbered]{algorithm2e}
\usepackage{siunitx}
\usepackage{mathtools}

\usepackage{mathrsfs}

\usepackage{multicol}
\usepackage{enumitem}
\usepackage{float}
\usepackage{tikz}
\usepackage{framed}

\makeatletter
\newcommand{\vast}{\bBigg@{4}}
\newcommand{\Vast}{\bBigg@{5}}
\makeatother

\newtheorem{theorem}{Theorem}[section]

\newtheorem{definition}[theorem]{Definition}
\newtheorem{lemma}[theorem]{Lemma}
\newtheorem{remark}[theorem]{Remark}
\newtheorem{proposition}[theorem]{Proposition}
\newtheorem{corollary}[theorem]{Corollary}

\newcommand{\bC}{\mathbb{C}}

\newcommand{\bN}{\mathbb{N}}

\newcommand{\bR}{\mathbb{R}}

\newcommand{\bZ}{\mathbb{Z}}
\DeclareSymbolFont{bbold}{U}{bbold}{m}{n}
\DeclareSymbolFontAlphabet{\mathbbold}{bbold}
\newcommand{\One}{\mathbbold{1}}

\renewcommand{\emptyset}{\varnothing}

\DeclareMathOperator{\vprod}{prod}

\DeclareMathOperator{\maxroot}{max\,root}

\DeclareMathOperator{\maxsupp}{max\,supp}

\renewcommand{\epsilon}{\varepsilon}
\renewcommand{\Tilde}{\widetilde}
\renewcommand{\hat}{\widehat}

\newcommand{\SU}{\mathrm{SU}}

\newcommand{\Sym}{\mathrm{Sym}}

\newcommand\numberthis{\addtocounter{equation}{1}\tag{\theequation}}

\newcommand\zzero{\boldsymbol{0}}
\newcommand\oone{\boldsymbol{1}}

\def\scrS{\mathscr{S}}

\def\calK{\mathcal{K}}

\def\calP{\mathcal{P}}

\def\calR{\mathcal{R}}
\def\calS{\mathcal{S}}

\def\calV{\mathcal{V}}
\def\calW{\mathcal{W}}
\def\calX{\mathcal{X}}

\def\aa{\bm{a}}
\newcommand\bb{\bm{b}}

\newcommand\ee{\bm{e}}

\newcommand\kk{\bm{k}}

\newcommand\eell{\bm{\ell}}

\newcommand\qq{\bm{q}}

\newcommand\nn{\bm{n}}
\newcommand\rr{\bm{r}}
\renewcommand\ss{\bm{s}}
\newcommand\uu{\bm{u}}
\newcommand\vv{\bm{v}}

\newcommand\xx{\bm{x}}

\newcommand\yy{\bm{y}}

\def\tt{\bm{t}}
\newcommand\mm{\bm{m}}

\newcommand\aalpha{\boldsymbol{\alpha}}

\usepackage{authblk}

\title{Generalization of an Inequality for Finite Free Additive Convolution\thanks{This research was partially supported by 
	ONR Award N00014-24-12611.}}
\author[1]{Xifan Yu\thanks{Email: \texttt{xifan.yu@yale.edu}.}}
\affil[1]{Department of Computer Science, Yale University}

\begin{document}

\pagenumbering{roman}

\maketitle

\thispagestyle{empty}

\begin{abstract}
    Kunisky, Spielman, and Yu (2026) established the following inequality for the finite free additive convolution of polynomials: if $p(x)$ and $q(x)$ are monic real-rooted polynomials of degree $n$, then for every $x \in \bR$,
    \[(p \boxplus_n q)^2(x) \ge (p^2 \boxplus_{2n} q^2)(x),\]
    where $\boxplus_n$ is the finite free additive convolution operation on polynomials of degree $n$.

    In this work, we generalize the inequality to the finite free additive convolution of $d$ polynomials for arbitrary $d \ge 2$. We prove that if $p_1(x), \dots, p_d(x)$ are $d$ monic real-rooted polynomials of degree $n$, then for every $x \in \bR$,
    \[(p_1 \boxplus_n \dots \boxplus_n p_d)^2(x) \ge (p_1^2 \boxplus_{2n} \dots \boxplus_{2n} p_d^2)(x).\]
\end{abstract}

\clearpage

\pagestyle{empty}

\tableofcontents

\clearpage

\pagestyle{plain}
\pagenumbering{arabic}

\allowdisplaybreaks{

\section{Introduction}

The \emph{finite free convolution} operations are operations on univariate polynomials, developed in a series of works by Marcus, Spielman, and Srivastava \cite{MSS-2015-InterlacingFamiliesI,MSS-2015-InterlacingFamiliesII,MSS-2022-InterlacingFamiliesIII,MSS-2018-InterlacingFamiliesIV}. These operations are central to the theory of finite free probability, which has been studied \cite{MSS-2022-FiniteFreeConvolution,Marcus-2021-PolynomialConvolutionsFiniteFreeProbability,AP-2018-CumulantsFiniteFreeConvolution,GM-2020-CrystallizationRandomMatrixOrbits,AGVP-2023-FiniteFreeCumulants} parallel to the classical free probability theory, and has found many applications in theoretical computer science such as the construction of bipartite Ramanujan graphs \cite{MSS-2018-InterlacingFamiliesIV, cohen2016ramanujan, gribinski2021existence} and restricted invertibility \cite{MSS-2022-InterlacingFamiliesIII, Marcus-2021-PolynomialConvolutionsFiniteFreeProbability}.

The definition of finite free convolutions of polynomials is as follows.
\begin{definition}[Finite free convolutions]
    For complex univariate polynomials
    \begin{align*}
        p(x) = \sum_{i=0}^n x^{n-i} (-1)^i a_i  \qquad \text{ and } \qquad q(x) = \sum_{i=0}^n x^{n-i} (-1)^i b_i
    \end{align*}
    of degree at most $n$ with $a_i, b_i \in \bC$, the \emph{$n$th finite free additive convolution} of $p$ and $q$ and the \emph{$n$th finite free multiplicative convolution} of $p$ and $q$ are defined, respectively, by
    \begin{align*}
        (p \boxplus_n q)(x) &\colonequals \sum_{k=0}^n x^{n-k} (-1)^k \sum_{\substack{0 \leq i, j \leq k \\ i+j=k}} \frac{(n-i)!(n-j)!}{n!(n-k)!}a_ib_j,\\
        (p \boxtimes_n q)(x) &\colonequals \sum_{i=0}^n x^{n-i} (-1)^i \frac{a_ib_i}{\binom{n}{i}}.
    \end{align*}
\end{definition}

These operations have useful expressions in terms of the roots of the polynomials as follows. Using the bilinearity of the finite free convolutions, the identities below follow from iterating the identities of \cite[Proposition~1.5]{kunisky2026inequalities}.
\begin{proposition}
    \label{prop:real-rooted-ffc}
    Fix $d \ge 2$. For $d$ monic real-rooted polynomials
    \begin{align*}
        p_j(x) &= \prod_{i=1}^n (x - \alpha^{(j)}_{i}), \quad \text{ for } 1 \le j \le d
    \end{align*}
    of degree $n$, their finite free additive convolution and finite free multiplicative convolution take the forms of
    \begin{align*}
        (p_1 \boxplus_n p_2 \boxplus_n \dots \boxplus_n p_d)(x) &= \frac{1}{(n!)^d} \sum_{\pi_1, \dots, \pi_d \in \calS_n} \prod_{i=1}^n (x - \alpha^{(1)}_{\pi_1(i)} - \alpha^{(2)}_{\pi_2(i)} -\dots - \alpha^{(d)}_{\pi_d(i)}),\\
        (p_1 \boxtimes_n p_2 \boxtimes_n \dots \boxtimes_n p_d)(x) &= \frac{1}{(n!)^d} \sum_{\pi_1, \dots, \pi_d \in \calS_n} \prod_{i=1}^n (x - \alpha^{(1)}_{\pi_1(i)}\alpha^{(2)}_{\pi_2(i)} \dots\alpha^{(d)}_{\pi_d(i)}).
    \end{align*}
\end{proposition}

\subsection{Main Result}

In a recent work, Kunisky, Spielman, and the author \cite{kunisky2026inequalities} established the following inequalities for finite free convolutions of real-rooted polynomials.
\begin{theorem}[{\cite[Theorem~1.6]{kunisky2026inequalities}}]\label{thm:ffc-inequality}
    Let $p(x), q(x)$ be monic real-rooted polynomials of degree $n$. Then, for every $x \in \bR$,
    \begin{align*}
        (p \boxplus_n q)^2(x) &\ge (p^2 \boxplus_{2n} q^2)(x),\\
        (p \boxtimes_n q)^2(x) &\ge (p^2 \boxtimes_{2n} q^2)(x).
    \end{align*}
\end{theorem}

Our main result is a generalization of the inequality above for the finite free additive convolution to any $d \ge 2$ polynomials. We present its proof in Section~\ref{sec:FFC}.

\begin{theorem}[This work] \label{thm:multi-ffc-inequality}
Let $d \ge 2$, and $p_1(x), \dots, p_d(x)$ be $d$ monic real-rooted polynomials of degree $n$. Then, for every $x \in \bR$,
\begin{align*}
    (p_1 \boxplus_n \dots \boxplus_n p_d)^2(x) \ge (p_1^2 \boxplus_{2n} \dots \boxplus_{2n} p_d^2)(x).
\end{align*}
\end{theorem}

\begin{remark}
    One may be tempted to ask if the inequality for finite free multiplicative convolution in Theorem~\ref{thm:ffc-inequality} also generalizes to arbitrary $d \ge 2$ polynomials. The answer is no. For polynomials $p_1 = p_2 = p_3 = x^2 - 1$,
    \begin{align*}
        (p_1 \boxtimes_2 p_2 \boxtimes_2 p_3)^2 = (x^2 - 1)^2, \quad p_1^2 \boxtimes_4 p_2^2 \boxtimes_4 p_3^2 = x^4 - \frac{2}{9}x^2 + 1,
    \end{align*}
    and their difference is $-\frac{16}{9}x^2$.

    Moreover, we remark that $p_1 \boxtimes_n \dots \boxtimes_n p_d$ need not be real-rooted for real-rooted $p_1, \dots, p_d$.
\end{remark}

As a corollary of Theorem~\ref{thm:multi-ffc-inequality}, we obtain the following monotone convergence result of extremal roots of a sequence of finite free additive convolutions of powers of polynomials. The proof is identical to that of \cite[Corollary~1.10]{kunisky2026inequalities}, and we include it here for completeness.

\begin{corollary}
    Let $d\ge 2$, and $p_1(x), \dots, p_d(x)$ be $d$ monic real-rooted polynomials of degree $n$.
    Then, the sequence $\left\{\maxroot(p_1^{2^k} \boxplus_{2^k n} \dots \boxplus_{2^k n}  p_d^{2^k})\right\}_{k \in \bN}$ is monotonically non-decreasing and converges to $\maxsupp(\mu_{p_1} \boxplus \dots \boxplus \mu_{p_d})$, where $\mu_p$ is the empirical root distribution of a real-rooted polynomial $p$, and $\boxplus$ is the free additive convolution.
\end{corollary}

\begin{proof}
Define $\rho \colonequals \maxroot(p_1 \boxplus_n \dots \boxplus_n p_d)$.
Then, $(p_1 \boxplus_n \dots \boxplus_n p_d)(\rho) = 0$, and \[(p_1^2 \boxplus_{2n} \dots \boxplus_{2n} p_d^2)(\rho) \le (p_1 \boxplus_n \dots \boxplus_n p_d)^2(\rho) \le 0\] by Theorem~\ref{thm:multi-ffc-inequality}. Since $p_1^2 \boxplus_{2n} \dots \boxplus_{2n} p_d^2$ is monic and positive on inputs greater than its largest root, it holds that
\[ \maxroot(p_1 \boxplus_n \dots \boxplus_n p_d) \le \maxroot(p_1^2 \boxplus_{2n} \dots \boxplus_{2n} p_d^2). \]
Iterating this, for any $k \ge 0$, we obtain a chain of inequalities
\[ \maxroot(p_1 \boxplus_n \dots \boxplus_n p_d) \le \maxroot(p_1^2 \boxplus_{2n} \dots \boxplus_{2n} p_d^2) \le \dots \le \maxroot(p_1^{2^k} \boxplus_{2^k n} \dots \boxplus_{2^k n} p_d^{2^k}). \]

By \cite[Theorem~4.1]{arizmendi2026free}, we have the weak convergence
\[   \mu_{p_1^{\ell}\boxplus_{\ell n} \dots \boxplus_{\ell n} p_d^{\ell}}
  \xrightarrow[\ell \to \infty]{}
  \mu_{p_1}\boxplus \dots \boxplus \mu_{p_d}. \]
Since every neighborhood of $\maxsupp(\mu_{p_1} \boxplus \dots \boxplus \mu_{p_d})$ has positive measure under $\mu_{p_1}\boxplus \dots \boxplus \mu_{p_d}$, the weak convergence implies
\[ \maxsupp(\mu_{p_1} \boxplus \dots \boxplus \mu_{p_d}) \le \liminf_{\ell \to \infty} \,\maxroot(p_1^{\ell}\boxplus_{\ell n} \dots \boxplus_{\ell n} p_d^{\ell}). \]
On the other hand, \cite[Theorem~4.2]{Srivastava-2024-RamanujanSurvey} gives for every $\ell \ge 1$,
\[ \maxroot(p_1^{\ell}\boxplus_{\ell n} \dots \boxplus_{\ell n} p_d^{\ell}) \le \maxsupp(\mu_{p_1} \boxplus \dots \boxplus \mu_{p_d}). \]

We thus conclude that $\left\{\maxroot(p_1^{2^k} \boxplus_{2^k n} \dots \boxplus_{2^k n}  p_d^{2^k})\right\}_{k \in \bN}$ is monotonically non-decreasing and converges to $\maxsupp(\mu_{p_1} \boxplus \dots \boxplus \mu_{p_d})$.
\end{proof}

\subsection{Discussion of Proof Techniques}

A naive attempt for proving the inequality for $d$ polynomials in Theorem~\ref{thm:multi-ffc-inequality} might be to apply the inequality for $2$ polynomials in Theorem~\ref{thm:ffc-inequality} iteratively. However, this quickly runs into an obstacle:
\begin{align*}
    (p_1 \boxplus_n p_2 \boxplus_n p_3)^2(x)\overset{\text{Thm.~\ref{thm:ffc-inequality}}}{\ge} ((p_1 \boxplus_n p_2)^2 \boxplus_{2n} p_3^2)(x) \overset{?}{\ge} (p_1^2 \boxplus_{2n} p_2^2 \boxplus_{2n} p_3^2)(x),
\end{align*}
where the second inequality is generally not true as the finite free convolution does not preserve the polynomial order $p(x) \ge q(x) \nRightarrow (p \boxplus_n r)(x) \ge (q \boxplus_n r)(x)$. We remark that even with a sum-of-squares proof of Theorem~\ref{thm:ffc-inequality}, which is supplied by \cite[Theorem~3.3]{kunisky2026inequalities}, the inequality above is still not true.

We also remark that the obvious connection to permanents is lost once $d \ge 3$, so we cannot follow the strategy of \cite{kunisky2026inequalities} of relating the finite free convolution of two real-rooted polynomials to the permanent of some rank-$2$ matrix.

\paragraph{Proof Overview}

In this work, our main technical tool is an encoding (Proposition~\ref{prop:inner-product-encoding}) of the finite free additive convolution of $d$ real-rooted polynomials using the apolar inner product\footnote{The proof of \cite{kunisky2026inequalities} also uses an encoding of the finite free convolution of $p(x)$ and $q(x)$ using an apolar inner product. However, different from our case, the inner product they use is between two homogeneous polynomials of symmetric roles, with one encoding the roots of $p(x)$ and the other encoding the roots of $q(x)$.} between two specific multi-homogeneous polynomials termed the $\Phi$-polynomial, which encodes the roots of the input polynomials $p_1(x), \dots, p_d(x)$, and the $\Psi$-polynomial, which encodes the structure of the finite free additive convolution. 

As in \cite{kunisky2026inequalities}, we then apply a decomposition (Theorem~\ref{thm:inner-product-decom-multi}) of the apolar inner product for multi-homogeneous polynomials. By induction, we arrive at Theorem~\ref{thm:chi-SoS-decom}, which expresses the difference between the two sides of the inequality as a linear combination of squared polynomials. 

Unlike \cite[Theorem~3.3]{kunisky2026inequalities} which writes the difference as a sum-of-squares polynomial with closed-form coefficients that are clearly nonnegative, the coefficients multiplying the squared polynomials that we obtain in Theorem~\ref{thm:chi-SoS-decom} involve alternating sums that are not obviously nonnegative. Our final step is then to prove that these alternating sums are nonnegative (Theorem~\ref{thm:C-nonnegative}), which would establish that Theorem~\ref{thm:chi-SoS-decom} gives a sum-of-squares proof of our main result, Theorem~\ref{thm:multi-ffc-inequality}.

To prove the nonnegativity of the coefficients in Theorem~\ref{thm:chi-SoS-decom}, we show that these coefficients can be expressed in terms of the expansion coefficients of some polynomial in the basis of Jacobi polynomials (Proposition~\ref{prop:C-lambda}). We then make use of Gasper's theorem (Theorem~\ref{thm:gasper}) about nonnegative linearization of products of Jacobi polynomials to finish the proof of Theorem~\ref{thm:C-nonnegative}.

\subsection{Role of Artificial Intelligence}
\label{sec:role-AI}

In an interactive session, GPT 5.6 Sol Ultra provided a proof of the generalized finite free additive convolution inequality for arbitrary $d \ge 2$ polynomials. The author worked with GPT 5.6 Sol Ultra and GPT 6 Astra Pro to present a simplified version and improve the readability of the proof. GPT 6 Astra Pro helped with the simplification of the combinatorial sums appearing in Section~\ref{sec:chi-SoS-decom}, and identified Gasper's theorem as the main tool in the current proof of the nonnegativity of the coefficients in Section~\ref{sec:C-nonnegative}.

\subsection{Acknowledgements}

The author would like to thank Daniel Spielman and Dmitriy Kunisky for helpful discussions on the project.

\section{Preliminaries on Multi-Homogeneous Polynomials}

\subsection{Notations}

Throughout the paper, we use bold letters such as $\kk, \nn, \aa$ for vectors of numbers or variables and non-bold letters such as $k, n, a$ for numbers or variables.

Let $n \in \bN$. For $k \in \bZ$, if $k < 0$ or $k > n$, we set $\binom{n}{k} = 0$ by convention. For $z \in \bC$, we denote the $n$th rising factorial of $z$ as $z^{(n)} \colonequals z(z+1)\dots(z+n-1)$ if $n \ge 1$, and by convention we set $z^{(0)} = 1$. For $\uu = (u_1, \dots, u_n) \in \bR^n$ and $I \subseteq [n]$ of size $m$, we will use $\uu_I = (u_i)_{i \in I} \in \bR^m$ to denote the vector containing entries of $\uu$ at coordinates in $I$. We will denote the vector obtained by duplicating each entry of $\uu$ by $\uu^{\circ 2} \colonequals (u_1, \dots, u_n, u_1, \dots, u_n) \in \bR^{2n}$.

Fix $d \ge 1$ and $\aa = (a_1, \dots, a_d),\bb = (b_1, \dots, b_d) \in \bN^d$. We denote $|\aa| \colonequals \sum_{i=1}^d a_i$ to be the sum of $\aa$'s entries. We say $\aa = \bb$ if $a_i = b_i$ for every $1\le i \le d$, and we say $\aa \le \bb$ if $a_i \le b_i$ for every $1\le i \le d$. We will denote $\aa + \bb \colonequals (a_1+b_1, \dots, a_d + b_d) \in \bN^d$, and $\bb - \aa \colonequals (b_1-a_1, \dots, b_d-a_d) \in \bN^d$ if $\aa \le \bb$. We write $\max(\aa, \bb)$ and $\min(\aa, \bb)$ for the entry-wise maximum and minimum of $\aa$ and $\bb$. For $t \in \bN$, we will denote $t\aa \colonequals (ta_1, \dots, ta_d) \in \bN^d$. We write $\zzero \colonequals (0, \dots, 0)$ and $\oone \colonequals (1, \dots, 1)$. For $1\le i \le d$, we use $\ee_i \in \bN^d$ to denote the vector with the $i$th coordinate $1$ and the rest of the coordinates $0$. We will write
\[\vprod(\aa) \colonequals \prod_{i=1}^d a_i,\qquad \aa! \colonequals \prod_{i=1}^d a_i!, \qquad \binom{\bb}{\aa} \colonequals \prod_{i=1}^d \binom{b_i}{a_i}.\]
Not to be confused with the coordinate-wise binomial coefficient, if $N = |\aa|$, we sometimes write the multinomial coefficent as
\[\binom{N}{\aa} \colonequals \binom{N}{a_1, \dots, a_d} = \frac{N!}{\aa!}.\]
For $\xx = (x_1, \dots, x_d)$ of indeterminates, we denote $\xx^{\aa} \colonequals \prod_{i=1}^d x_i^{a_i}$. For $I \subseteq [d]$, we overload the notation and denote $\xx^I \colonequals \prod_{i \in I} x_i$. For $0 \le k \le n$ and $\yy = (y_1, \dots, y_n)$, we denote the $k$th elementary symmetric polynomial in the variables $\yy$ as
\[\sigma_k(\yy) \colonequals \sum_{\substack{I \subseteq [n]: |I| = k}} \yy^I.\]

\subsection{Multi-Homogeneous Polynomials and Apolar Inner Product Structure}

Our arguments will relate the finite free additive convolutions to certain inner products of multi-homogeneous polynomials.
We first define the spaces of multi-homogeneous polynomials.

\begin{definition}[Multi-homogeneous polynomials]
    \label{def:hom}
    Fix $d \ge 1$ and $(m_i)_{i=1}^d \in \bN^d$. Let $(x_{i,j}: 1 \le i \le d, 1\le j \le m_i)$ be distinct indeterminates and $\xx_i \colonequals (x_{i,1}, \dots, x_{i,m_i})$ for $1\le i \le d$. We write \[\mathbb{R}[\xx_1;\xx_2;\dots; \xx_d]_{(n_1, \dots, n_d)}\] for the space of real multi-homogeneous polynomials in the variables $(\xx_1, \dots, \xx_d)$ of multi-degree $(n_1, \dots, n_d)$, i.e., the polynomials homogeneous of degree $n_i$ in $\xx_i$ for every $1 \le i \le d$.

    We will also use the following special notation for the case $m_1 = m_2 = \dots = m_d = 2$.
    In this case, we will always call the variables involved $(x_1, y_1, x_2, y_2, \dots, x_d, y_d)$. For $\nn = (n_1, \dots, n_d) \in \bN^d$, we will use
    \begin{align*}
        \calW_{\nn} \colonequals \bR[x_1,y_1;x_2,y_2;\dots;x_d,y_d]_{\nn}
    \end{align*}
    to denote the space of these real multi-homogeneous polynomials of multi-degree $\nn$. Let $\xx \colonequals (x_1, \dots, x_d)$ and $\yy \colonequals (y_1, \dots, y_d)$. A polynomial in $\calW_{\nn}$ can then be expressed in the form \[\sum_{\substack{\kk \in \bN^d: \zzero \le \kk \le \nn }} a_{\kk} \xx^{\kk} \yy^{\nn - \kk} = \sum_{\substack{\kk = (k_1, \dots, k_d):\\ \zzero \le \kk \le \nn }} a_{\kk} \prod_{i=1}^d x_i^{k_i} y_i^{n_i-k_i},\] where $a_{\kk} \in \bR$ for $\zzero \le \kk \le \nn$.
\end{definition}

We will use the following inner product of multi-homogeneous polynomials,  also sometimes called the \emph{Fischer} or \emph{Bombieri inner product} \cite[Equation~(2.3)]{Reznick-1996-HomogeneousPolynomial}.
\begin{definition}[Apolar inner product]
    We define an inner product on $\calW_{\nn}$ for each $d \geq 1$ and $\nn = (n_1, \dots, n_d) \in \bN^d$ as follows.
    On monomials, we set
    \[ \langle \xx^{\aa}\yy^{\nn - \aa}, \xx^{\bb}\yy^{\nn - \bb}\rangle \colonequals \begin{cases}
        \aa! (\nn-\aa)! & \quad\text{if } \aa = \bb, \\ 0 & \quad\text{otherwise.}
    \end{cases}\]
    We then extend to arbitrary inner products $\langle f, g \rangle$ for $f, g \in \calW_{\nn}$ bilinearly.
\end{definition}

\subsection{Decomposition of Apolar Inner Product on \texorpdfstring{$\calW_{\nn} \otimes \calW_{\nn}$}{$\calW_n \otimes \calW_n$} }

We will consider some additional spaces of polynomials important for our analysis. For $d \ge 1$ and $\nn = (n_1, \dots, n_d) \in \bN^d$, the tensor product space \[\calW_{\nn} \otimes \calW_{\nn} \cong \bR[x_1^{(1)},y_1^{(1)};\dots;x_d^{(1)},y_d^{(1)}]_{\nn} \otimes \bR[x_1^{(2)},y_1^{(2)};\dots;x_d^{(2)},y_d^{(2)}]_{\nn}\] consists of polynomials
\begin{align*}
    &\sum_{\substack{\kk^{(1)},\kk^{(2)} \in \bN^d:\\ \zzero \le \kk^{(1)}, \kk^{(2)} \le \nn  }} a_{\kk^{(1)},\kk^{(2)}} (\xx^{(1)})^{\kk^{(1)}}(\yy^{(1)})^{\nn-\kk^{(1)}}(\xx^{(2)})^{\kk^{(2)}}(\yy^{(2)})^{\nn-\kk^{(2)}}\\
    &= \sum_{\substack{\kk^{(1)} = (k_1^{(1)}, \dots, k_d^{(1)}),\\ \kk^{(2)}= (k_1^{(2)}, \dots, k_d^{(2)}),\\
    \zzero \le \kk^{(1)},\kk^{(2)} \le \nn  }} a_{\kk^{(1)},\kk^{(2)}} \prod_{t\in \{1,2\} } \prod_{i=1}^d (x_i^{(t)})^{k^{(t)}_i} (y_i^{(t)})^{n_i - k^{(t)}_i},
\end{align*}
where for $t \in \{1,2\}$, we denote $\xx^{(t)} \colonequals (x_1^{(t)}, \dots, x_d^{(t)})$ and $\yy^{(t)} \colonequals (y_1^{(t)}, \dots, y_d^{(t)})$.

We will also consider the subspace of $\calW_{\nn} \otimes \calW_{\nn}$ consisting of polynomials symmetric in each of the $d$ tensor components. More precisely, for $1\le i \le d$, we define $\Sigma_i: \calW_{\nn} \otimes \calW_{\nn} \to \calW_{\nn} \otimes \calW_{\nn}$ to be the operator that swaps the variable pairs $(x_i^{(1)}, y_i^{(1)})$ and $(x_i^{(2)}, y_i^{(2)})$. Then, we define the partially symmetric tensor product space
\begin{align*}
    \calV_{\nn} \colonequals \Sym^2(\calW_{n_1}) \otimes \dots \otimes \Sym^2(\calW_{n_d}) \subseteq \calW_{\nn}\otimes \calW_{\nn}
\end{align*}
to be the subspace of polynomials $F \in \calW_{\nn}\otimes \calW_{\nn}$ symmetric in each of the $d$ tensor components, i.e.,
for any $F \in \calV_{\nn}$, $\Sigma_i F = F$ for every $1\le i \le d$. Note that for any polynomial $f(\xx, \yy) = \prod_{i=1}^d f_i(x_i,y_i) \in \calW_{\nn}$ that factorizes in the $d$ variable pairs, the tensor \[f \otimes f \colonequals f(\xx^{(1)},\yy^{(1)})f(\xx^{(2)},\yy^{(2)}) = \prod_{i=1}^d f_i(x_i^{(1)},y_i^{(1)})f_i(x_i^{(2)},y_i^{(2)})\]
belongs to the partially symmetric tensor product space $\calV_{\nn}$.

The following proposition follows directly from the definition of the $\Sigma_i$ operators.

\begin{proposition} \label{prop:Sigma}
    Let $d \ge 1$ and $\nn = (n_1, \dots, n_d) \in \bN^d$.  Then,
    \begin{enumerate}
        \item For any $1\le i,j\le d$, $\Sigma_i$ and $\Sigma_j$ commute, i.e., $\Sigma_i \Sigma_j = \Sigma_j \Sigma_i$.
        \item For $1\le i \le d$, $\Sigma_i^2 = 1$ is the identity map on $\calW_{\nn} \otimes \calW_{\nn}$.
        \item For $1\le i \le d$, $\Sigma_i$ is self-adjoint with respect to the apolar inner product: for any $F,G \in \calW_{\nn}\otimes \calW_{\nn}$, $\langle F, \Sigma_i G\rangle = \langle \Sigma_i F, G\rangle$. 
    \end{enumerate}
\end{proposition}

When the number of tensor components is $d=1$ and $n \in \bN$, the space $\calW_n = \bR[x,y]_n$ is simply the space of homogeneous bivariate polynomials of degree $n$. We have the following decomposition\footnote{This decomposition is obtained using the Clebsch-Gordan decomposition of $\Sym^2(\calW_n)$ into irreducible $\SU_2$ representations after complexification. For more details, we refer the interested readers to Section 2 of \cite{kunisky2026inequalities}.} of inner product on the space $\Sym^2(\calW_n)$.
\begin{theorem}[{\cite[Theorem~2.13]{kunisky2026inequalities}}] \label{thm:inner-product-decom-single}
    Let $n \in \bN$. The Cayley's $\Omega$ process is the differential operator $\Omega: \calW_m \otimes \calW_m \to \calW_{m-1} \otimes \calW_{m-1}$ defined by \[\Omega \colonequals \partial_{x^{(1)}}\partial_{y^{(2)}} - \partial_{y^{(1)}}\partial_{x^{(2)}}.\] The restitution (or trace) operator is the map $\calR: \calW_m \otimes \calW_m \to \calW_{2m}$ that sends any polynomial $F(x^{(1)},y^{(1)},x^{(2)},y^{(2)}) \in \calW_m \otimes \calW_m$
 to    \[(\calR F)(x,y) \colonequals F(x,y,x,y).\]
 For $0 \le k \le n$, define the operator $\tau_k: \calW_n \otimes \calW_n \to \calW_{2n-2k}$ \footnote{When $F = f\otimes g =  f(x^{(1)}, y^{(1)})g(x^{(2)}, y^{(2)})$, $\tau_k(f \otimes g)$ is also called the $k$th transvectant of $f$ and $g$.} by
 \[\tau_{k} \colonequals \calR \Omega^k.\]

 Then, for any $F, G \in \Sym^2(\calW_n)$, we have
 \begin{align*}
     \langle F, G\rangle = \sum_{k=0}^{\lfloor n/2\rfloor} c_{n,k} \langle \tau_{2k}(F), \tau_{2k}(G) \rangle, 
 \end{align*}
 with coefficients
 \[ c_{n, k} = \frac{(2n-4k+1)((n-2k)!)^2}{(2k)!(2n-2k+1)!}. \]
\end{theorem}

Now we return to the setting when the number of tensor components is $d \ge 1$. For multi-degree $\nn = (n_1, \dots, n_d) \in \bN^d$, since $\calV_{\nn} = \Sym^2(\calW_{n_1}) \otimes \dots \otimes \Sym^2(\calW_{n_d})$ is the tensor product of spaces $\Sym^2(\calW_n)$, we may apply Theorem~\ref{thm:inner-product-decom-single} to each tensor component and obtain a decomposition of inner product on the space $\calV_{\nn}$. In fact, we will show that more generally, the same decomposition holds for $\langle F, G \rangle$ where $G \in \calW_{\nn} \otimes \calW_{\nn}$ is arbitrary, provided that $F \in \calV_{\nn}$.

\begin{theorem} \label{thm:inner-product-decom-multi}
    Let $d \ge 1$ and $\nn = (n_1, \dots, n_d) \in \bN^d$. For $1\le i \le d$, we define $\Omega_i: \calW_{\mm} \otimes \calW_{\mm} \to \calW_{\mm - \ee_i} \otimes \calW_{\mm - \ee_i}$ to be the Cayley's $\Omega$ process that acts on the $i$th tensor component, given by
    \[\Omega_i \colonequals \partial_{x_i^{(1)}}\partial_{y_i^{(2)}} - \partial_{y_i^{(1)}}\partial_{x_i^{(2)}}.\]
    The restitution (or trace) operator is the map $\calW_{\mm} \otimes \calW_{\mm} \to \calW_{2\mm}$ that sends any polynomial $F(\xx^{(1)},\yy^{(1)},\xx^{(2)},\yy^{(2)}) \in \calW_{\mm} \otimes \calW_{\mm}$ to
    \[(\calR F)(\xx, \yy) = F(\xx,\yy,\xx,\yy).\]
    For $\zzero \le \kk \le \nn$, define the operator $\tau_{\kk}: \calW_{\nn} \otimes \calW_{\nn} \to \calW_{2\nn - 2\kk}$ by
    \[\tau_{\kk} \colonequals \calR \prod_{i=1}^d \Omega_i^{k_i}, \quad\text{ for } \kk = (k_1, \dots, k_d).\]
    
    Then, for any $F \in \calV_{\nn}$ and $G \in \calW_{\nn} \otimes \calW_{\nn}$,
    \begin{align*}
        \langle F, G\rangle = \sum_{\substack{\kk \in \bN^d:\\ \zzero \le 2\kk \le \nn} } c_{\nn,\kk} \langle \tau_{2\kk}(F), \tau_{2\kk}(G) \rangle,
    \end{align*}
    with coefficients
    \begin{align*}
        c_{\nn,\kk} \colonequals \frac{\vprod(2\nn-4\kk+\oone)((\nn-2\kk)!)^2}{(2\kk)!(2\nn-2\kk+\oone)!}.
    \end{align*}
\end{theorem}

\begin{proof}
    We first consider the case that $F,G \in \calV_{\nn}$. Note that $\tau_{\kk}$ is linear as $\calR$ and $\Omega_i$ is linear. By linearity of $\tau_{\kk}$, it suffices to establish the decomposition for factorized polynomials $\bigotimes_{i=1}^d F_i = F_1(x_1^{(1)},y_1^{(1)},x_1^{(2)},y_1^{(2)}) \dots F_d(x_d^{(1)},y_d^{(1)},x_d^{(2)},y_d^{(2)}) \in \calV_{\nn}$.

    For polynomials $F = \bigotimes_{i=1}^d F_i, G = \bigotimes_{i=1}^d G_i \in \calV_{\nn}$ with $F_i, G_i \in \Sym^2(\calW_{n_i})$ for $1\le i \le d$,
    \begin{align*}
        &\left\langle \bigotimes_{i=1}^d F_i, \bigotimes_{i=1}^d G_i\right\rangle\\
        &= \prod_{i=1}^d \langle F_i, G_i\rangle
        \intertext{Applying Theorem~\ref{thm:inner-product-decom-single} to each $\langle F_i, G_i\rangle$, we get}
        &= \prod_{i=1}^d \left(\sum_{k_i = 0}^{\lfloor n_i/2 \rfloor} c_{n_i,k_i} \langle\tau_{2k_i}(F_i), \tau_{2k_i}(G_i) \rangle\right)\\
        &= \sum_{\substack{\kk \in \bN^d:\\ \zzero \le 2\kk \le \nn} } \prod_{i=1}^d c_{n_i,k_i} \left\langle \bigotimes_{i=1}^d \tau_{2k_i}(F_i), \bigotimes_{i=1}^d \tau_{2k_i}(G_i)\right\rangle\\
        &= \sum_{\substack{\kk \in \bN^d:\\ \zzero \le 2\kk \le \nn} } c_{\nn, \kk} \left\langle\left(\calR\prod_{i=1}^d \Omega_i^{2k_i}\right)F, \left(\calR\prod_{i=1}^d \Omega_i^{2k_i}\right)G\right\rangle\\
        &= \sum_{\substack{\kk \in \bN^d:\\ \zzero \le 2\kk \le \nn} } c_{\nn,\kk} \langle \tau_{2\kk}(F), \tau_{2\kk}(G) \rangle.
    \end{align*}
    This establishes that for any $F,G \in \calV_{\nn}$, the stated decomposition of $\langle F, G \rangle$ holds.

    Next, we consider the case that $F \in \calV_{\nn}$ and $G \in \calW_{\nn}\otimes \calW_{\nn}$. We define the symmetrizer for $\calW_{\nn} \otimes \calW_{\nn}$ by
    \begin{align*}
        \scrS \colonequals \prod_{i=1}^d \frac{1 + \Sigma_i}{2}.
    \end{align*}
    Note that $\scrS: \calW_{\nn} \otimes \calW_{\nn}\to \calV_{\nn}$ sends any polynomial in $\calW_{\nn} \otimes \calW_{\nn}$ to $\calV_{\nn}$ and acts as the identity map on $\calV_{\nn}$. By Proposition~\ref{prop:Sigma}, for any $F, G \in \calW_{\nn} \otimes \calW_{\nn}$, it holds that $\langle \scrS F, G \rangle = \langle F, \scrS G \rangle$. Thus, for $F \in \calV_{\nn}$ and $G \in \calW_{\nn} \otimes \calW_{\nn}$, we have
    \begin{align*}
        &\langle F, G\rangle\\
        &= \langle \scrS F, G\rangle\\
        &= \langle F, \scrS G\rangle
        \intertext{Since both $F, \scrS G \in \calV_{\nn}$, we use the established decomposition for inner product on $\calV_{\nn}$ to get}
        &= \sum_{\substack{\kk \in \bN^d:\\ \zzero \le 2\kk \le \nn} } c_{\nn,\kk} \langle \tau_{2\kk}(F), \tau_{2\kk}(\scrS G) \rangle
        \intertext{Finally, note that $\Omega_i \Sigma_i = -\Sigma_i\Omega_i$ and $\Omega_j \Sigma_i =\Sigma_i\Omega_j$ for $j \ne i$. Using that $\tau_{2\kk} = \calR \prod_{i=1}^d \Omega_i^{2k_i}$, we see that $\tau_{2\kk} \Sigma_i = (-1)^{2k_i} \tau_{2\kk} = \tau_{2\kk}$. As a consequence, by the linearity of $\tau_{2\kk}$, it holds that $\tau_{2\kk}\scrS = \tau_{2\kk}\left(\prod_{i=1}^d \frac{1+\Sigma_i}{2} \right) =  \tau_{2k}$ and we get the desired decomposition}
        &= \sum_{\substack{\kk \in \bN^d:\\ \zzero \le 2\kk \le \nn} } c_{\nn,\kk} \langle \tau_{2\kk}(F), \tau_{2\kk}(G) \rangle.
    \end{align*}
\end{proof}

\section{Generalized Finite Free Additive Convolution Inequality} \label{sec:FFC}

The starting point of the proof of our main result, Theorem~\ref{thm:multi-ffc-inequality}, is an encoding of the finite free additive convolution of $d$ monic real-rooted polynomials using the apolar inner product on $\calW_{\nn} \otimes \calW_{\nn}$. To state the encoding, we use letters $\Phi$ and $\Psi$ for two special classes of polynomials defined below.

\begin{definition}[$\Phi$-polynomial]
    For a vector $\uu = (u_1, \dots, u_n) \in \bR^n$, we define
    \[\Phi_{\uu}(x,y) \colonequals \prod_{i=1}^n (u_i x + y) \in \bR[x,y]_n.\]

    Recall that for $I \subseteq [n]$ of size $m$, $\uu_I = (u_i)_{i \in I} \in \bR^m$. Thus,
     \[\Phi_{\uu_I}(x,y) \colonequals \prod_{i\in I} (u_i x + y) \in \bR[x,y]_m.\]
\end{definition}

\begin{definition}[$\Psi$-polynomial]
    Let $d\ge 1$, $\nn = (n_1, \dots, n_d) \in \bN^d$, and $N \in \bN$ satisfy that $N\oone \le \nn$. We define
    \begin{align*}
        \Psi_{N, \nn}(\xx, \yy) &\colonequals (-1)^N\sum_{\substack{\tt = (t_1, \dots, t_d) \in \bN^d:\\ |\tt| = N } } \binom{N}{t_1, \dots, t_d} \xx^{\tt} \yy^{\nn - \tt}\\
        &=(-1)^N\sum_{\substack{\tt = (t_1, \dots, t_d) \in \bN^d:\\ |\tt| = N } } \binom{N}{t_1, \dots, t_d} \prod_{j=1}^d x_j^{t_j} y_j^{n_j - t_j} \in \calW_{\nn}.
    \end{align*}
\end{definition}

The following proposition gives an encoding of the finite free additive convolution of $d$ real-rooted polynomials using an apolar inner product between the $\Phi$-polynomials and $\Psi$-polynomials.
\begin{proposition} \label{prop:inner-product-encoding}
    Let $d \ge 2$, and $p_1(x), \dots, p_d(x)$ be monic real-rooted polynomials of degree $n$.
    Suppose that $p_j(x) = \prod_{i=1}^n (x - \alpha_{i}^{(j)})$ for $1\le j \le d$. We denote the root vectors of $p_j$ as $\aalpha^{(j)} \colonequals (\alpha_{1}^{(j)}, \dots, \alpha_{n}^{(j)})$ for $1\le j \le d$.

    Then, for $\nn = n\oone \in \bN^d$,
    \begin{align*}
        (p_1 \boxplus_n \dots \boxplus_n p_d)(0) &= \frac{1}{(n!)^d} \left\langle \bigotimes_{j=1}^d \Phi_{\aalpha^{(j)}} , \Psi_{n, n\oone}(\xx, \yy)\right\rangle\\
        &= \frac{1}{(n!)^d} \left\langle \prod_{j=1}^d \Phi_{\aalpha^{(j)}}(x_j, y_j) , \Psi_{n, n\oone}(\xx, \yy)\right\rangle. 
    \end{align*}
\end{proposition}

\begin{proof}
    By Proposition~\ref{prop:real-rooted-ffc},
    \begin{align*}
        (p_1 \boxplus_n \dots \boxplus_n p_d)(0) &= \frac{(-1)^n}{(n!)^d} \sum_{\pi_1, \dots, \pi_d \in \calS_n} \prod_{i=1}^n \left(\alpha^{(1)}_{\pi_1(i)} + \dots + \alpha^{(d)}_{\pi_d(i)} \right)\\
        &= \frac{(-1)^n}{(n!)^d} \sum_{\pi_1, \dots, \pi_d \in \calS_n} \sum_{\substack{I_1, \dots, I_d:\\ I_1 \sqcup \dots \sqcup I_d = [n]} } \prod_{j=1}^d \prod_{i \in I_j} \alpha^{(j)}_{\pi_j(i)}\\
        &= \frac{(-1)^n}{(n!)^d}  \sum_{\substack{I_1, \dots, I_d:\\ I_1 \sqcup \dots \sqcup I_d = [n]} } \prod_{j=1}^d |I_j|!(n - |I_j|)! \cdot \sigma_{|I_j|}(\aalpha^{(j)})\\
        &= \frac{(-1)^n}{(n!)^d} \sum_{\substack{\tt = (t_1, \dots, t_d) \in \bN^d:\\ |\tt| = n } } \binom{n}{t_1, \dots, t_d} \prod_{j=1}^d t_j!(n-t_j)!\cdot\sigma_{t_j}(\aalpha^{(j)}).
    \end{align*}

    Note that for $1\le j \le d$, 
    \begin{align*}
        \Phi_{\aalpha^{(j)}}(x,y) &= \prod_{i=1}^n (\alpha^{(j)}_i x + y) = \sum_{s=0}^n \sigma_s(\aalpha^{(j)}) \cdot x^s y^{n-s}.
    \end{align*}
    Therefore,
    \begin{align*}
        &\frac{1}{(n!)^d} \left\langle \prod_{j=1}^d \Phi_{\aalpha^{(j)}}(x_j, y_j) , \Psi_{n, n\oone}(\xx, \yy)\right\rangle\\
        &= \frac{(-1)^n}{(n!)^d} \sum_{\substack{\tt = (t_1, \dots, t_d) \in \bN^d:\\ |\tt| = n } } \binom{n}{t_1, \dots, t_d} \left\langle \prod_{j=1}^d \left(\sum_{s_j=0}^n \sigma_{s_j}(\aalpha^{(j)}) \cdot x_j^{s_j} y_j^{n-s_j} \right),  \prod_{j=1}^d x_j^{t_j} y_j^{n_j - t_j}\right\rangle\\
        &= \frac{(-1)^n}{(n!)^d} \sum_{\substack{\tt = (t_1, \dots, t_d) \in \bN^d:\\ |\tt| = n } } \binom{n}{t_1, \dots, t_d} \prod_{j=1}^d t_j!(n-t_j)!\cdot\sigma_{t_j}(\aalpha^{(j)})
    \end{align*}
    as desired.
\end{proof}

To simplify the notations of our proof, we define the following $\calX$-polynomials to express the inner products between tensor products of $\Phi$-polynomials and $\Psi$-polynomials.
\begin{definition}[$\calX$-polynomial]
    Let $d\ge 1$, $\nn = (n_1, \dots, n_d) \in \bN^d$, and $N \in \bN$ satisfy that $N\oone \le \nn$. Consider vectors $\uu^{(j)} = (u^{(j)}_1, \dots, u^{(j)}_{n_j}) \in \bR^{n_j}$ for $1\le j \le d$. We define
    \begin{align*}
        \calX_{N,\nn}(\uu^{(1)}, \dots, \uu^{(d)}) \colonequals \left\langle \bigotimes_{j=1}^d \Phi_{\uu^{(j)}} , \Psi_{N, \nn}(\xx, \yy) \right\rangle.
    \end{align*}
    Note that $\calX_{N,\nn}(\uu^{(1)}, \dots, \uu^{(d)})$ is a homogeneous polynomial in $\uu^{(1)}, \dots, \uu^{(d)}$ of degree $N$.
\end{definition}

For a finite set $S$ of even cardinality, we write $\mathcal{P}_2(S)$ for the set of perfect matchings (pair partitions) of $S$, which are the partitions of $S$ into parts all of size exactly 2. We use the notation of $\Delta$-polynomials from \cite{kunisky2026inequalities} and a simple fact about them.

\begin{definition}[$\Delta$-polynomial]
    Let $\uu = (u_1, \dots, u_n) \in \bR^{n}$. For any $S \subseteq [n]$ of even size, define
    \begin{align*}
        \Delta_S(\uu) \colonequals \sum_{M \in \calP_2(S)} \prod_{ \{i,j\} \in M } (u_i - u_j)^2.
    \end{align*}
    By convention we take $\Delta_{\varnothing} = 1$.
    Note that $\Delta_S(\uu)$ is a homogeneous sum-of-squares polynomial in $\uu$ of degree $|S|$.
\end{definition}

\begin{lemma}[{\cite[Lemma~3.2]{kunisky2026inequalities}}]\label{lem:delta-contraction}
    Let $\uu = (u_1, \dots, u_n)^\top \in \bR^{n}$, $S \subseteq [n]$ be of even size $|S| = s$, and $0 \le t \le s$ be even. Then,
    \begin{align*}
        \sum_{\substack{T \subseteq S:\\ |T| = t}} \Delta_T(\uu) \Delta_{S \setminus T}(\uu) &= \binom{\frac{s}{2}}{\frac{t}{2}}\Delta_S(\uu).
    \end{align*}
\end{lemma}

We will prove the following results to obtain a sum-of-squares proof of Theorem~\ref{thm:multi-ffc-inequality}.

\begin{theorem}\label{thm:chi-SoS-decom}
    Fix $d \ge 2$. For $N \in \bN$ and $\nn = (n_1, \dots, n_d) \in \bN^d$ that satisfy $N\oone \le \nn$, define
    \begin{align}
        \calK_{N,\nn} \colonequals \{\kk \in \bN^d: 0 \le 2\kk \le \nn, |\kk| \le N, (N - |\kk|)\oone \le \nn - 2\kk\}. \label{eq:K-def}
    \end{align}

    Let $\uu^{(1)} \in \bR^{n_1}, \dots, \uu^{(d)} \in \bR^{n_d}$.  Then,
    \begin{align*}
        &\frac{\calX_{N, \nn}(\uu^{(1)},\dots, \uu^{(d)})^2}{(\nn!)^{2}} - \frac{\calX_{2N,2\nn}((\uu^{(1)})^{\circ 2},\dots, (\uu^{(d)})^{\circ 2})}{(2\nn)!}\\
        &= \sum_{\substack{\kk = (k_1, \dots, k_d) \in \calK_{N, \nn}:\\ \kk \ne \zzero} } C_{N,\nn,\kk} \sum_{\substack{I_j \subseteq [n_j],\\ |I_j| = n_j-2k_j,\\ 1\le j \le d } } \frac{\calX_{N-|\kk|, \nn - 2\kk}(\uu^{(1)}_{I_1},\dots, \uu^{(d)}_{I_d})^2}{((\nn - 2\kk)!)^2} \prod_{j=1}^d \Delta_{[n_j] \setminus I_j}(\uu^{(j)}),
    \end{align*}
    where the coefficients $C_{N,\nn,\kk}$ for $\kk = (k_1, \dots, k_d) \in \calK_{N, \nn} \setminus\{\zzero\}$ are given by
    \begin{align}
        C_{N,\nn,\kk} \colonequals \frac{(2N)!}{((N - |\kk|)!)^2 (2\nn)! } \sum_{\zzero \le \tt \le \kk} (-1)^{|\kk| - |\tt| + 1} \frac{((N-|\tt|)!)^2}{(2N-2|\tt|)!} B_{\nn,\kk}(\tt), \label{eq:coeff-C}
    \end{align}
    and
    \begin{align*}
        B_{\nn,\kk}(\tt) \colonequals \binom{\kk}{\tt} \frac{(\nn-2\kk)!(\nn-2\kk+\oone)!(2\nn-2\tt)!}{(\nn-\tt)!(\nn-\kk-\tt+\oone)!}, \quad \text{ for } \zzero \le \tt \le \kk.
    \end{align*}
\end{theorem}

\begin{theorem}\label{thm:C-nonnegative}
    Fix $d \ge 2$. Let $N \in \bN$ and $\nn = (n_1, \dots, n_d) \in \bN^d$ satisfy that $N\oone \le \nn$. Then, for every $\kk \in \calK_{N, \nn} \setminus \{\zzero\}$, $C_{N,\nn,\kk} \ge 0$ for the coefficient given in \eqref{eq:coeff-C}.
\end{theorem}

We defer the proof of Theorem~\ref{thm:chi-SoS-decom} to Section~\ref{sec:chi-SoS-decom} and the proof of Theorem~\ref{thm:C-nonnegative} to Section~\ref{sec:C-nonnegative}. We now give the proof of Theorem~\ref{thm:multi-ffc-inequality} using these two results.

\subsection{Proof of Theorem~\ref{thm:multi-ffc-inequality}}

    Fix $d \ge 2$ and $d$ monic real-rooted polynomials $p_1, \dots, p_d$ of degree $n$. Suppose for $1\le j \le d$, $p_j(x) = \prod_{i=1}^n (x - \alpha_i^{(j)})$ and $\aalpha^{(j)} \colonequals (\alpha_1^{(j)}, \dots, \alpha_n^{(j)})$. By Proposition~\ref{prop:inner-product-encoding},
    \begin{align*}
        (p_1 \boxplus_n \dots \boxplus_n p_d)(0) &= \frac{1}{(n!)^d} \left\langle \bigotimes_{j=1}^d \Phi_{\aalpha^{(j)}} , \Psi_{n, n\oone}(\xx, \yy)\right\rangle = \frac{\calX_{n,n\oone}(\aalpha^{(1)}, \dots, \aalpha^{(d)})}{(n!)^d},\\
        (p_1^2 \boxplus_{2n} \dots \boxplus_{2n} p_d^2)(0) &= \frac{1}{((2n)!)^d} \left\langle \bigotimes_{j=1}^d \Phi_{(\aalpha^{(j)})^{\circ 2}} , \Psi_{2n, 2n\oone}(\xx, \yy)\right\rangle = \frac{\calX_{2n,2n\oone}((\aalpha^{(1)})^{\circ 2}, \dots, (\aalpha^{(d)})^{\circ 2})}{((2n)!)^d}.
    \end{align*}
    By Theorem~\ref{thm:chi-SoS-decom},
    \begin{align*}
        &\frac{\calX_{n, n\oone}(\aalpha^{(1)},\dots, \aalpha^{(d)})^2}{(n!)^{2d}} - \frac{\calX_{2n,2n\oone}((\aalpha^{(1)})^{\circ 2},\dots, (\aalpha^{(d)})^{\circ 2})}{((2n)!)^d}\\
        &= \sum_{\substack{\kk = (k_1, \dots, k_d) \in \calK_{n, n\oone}:\\ \kk \ne \zzero} } C_{n,n\oone,\kk} \sum_{\substack{I_j \subseteq [n],\\ |I_j| = n-2k_j,\\ 1\le j \le d } } \frac{\calX_{n-|\kk|, n\oone - 2\kk}(\aalpha^{(1)}_{I_1},\dots, \aalpha^{(d)}_{I_d})^2}{((n\oone - 2\kk)!)^2} \prod_{j=1}^d \Delta_{[n] \setminus I_j}(\aalpha^{(j)}),
    \end{align*}
    which equals a homogeneous sum-of-squares polynomial in $\aalpha^{(1)}, \dots, \aalpha^{(d)}$ of degree $2n$, since by   Theorem~\ref{thm:C-nonnegative}, $C_{n,n\oone,\kk} \ge 0$ for $\kk \in \calK_{n, n\oone} \setminus \{\zzero\}$. Thus, 
    \begin{align}
        (p_1 \boxplus_n \dots \boxplus_n p_d)^2(0) \ge (p_1^2 \boxplus_{2n} \dots \boxplus_{2n} p_d^2)(0). \label{ineq:ffc-inequality-0}
    \end{align}

    For general $t \in \bR$, if we define $\Tilde{p}_1(x) \colonequals p_1(x+t)$, by Proposition~\ref{prop:real-rooted-ffc} we have
    \begin{align*}
        (p_1 \boxplus_n \dots \boxplus_n p_d)(t) &= (\Tilde{p}_1 \boxplus_n p_2 \boxplus_n \dots \boxplus_n p_d)(0),\\
        (p_1^2 \boxplus_{2n} \dots \boxplus_{2n} p_d^2)(t) &= (\Tilde{p}_1^2 \boxplus_{2n} p_2^2 \boxplus_{2n} \dots \boxplus_{2n} p_d^2)(0).
    \end{align*}
    Applying the inequality \eqref{ineq:ffc-inequality-0} to $\Tilde{p}_1, p_2, \dots, p_d$, we conclude that for any $t \in \bR$,
    \begin{align*}
        (p_1 \boxplus_n \dots \boxplus_n p_d)^2(t) \ge (p_1^2 \boxplus_{2n} \dots \boxplus_{2n} p_d^2)(t).
    \end{align*}

\section{Proof of Theorem~\ref{thm:chi-SoS-decom}} \label{sec:chi-SoS-decom}

In this section, we establish the decomposition of 
\[\frac{\calX_{N, \nn}(\uu^{(1)},\dots, \uu^{(d)})^2}{(\nn!)^{2}} - \frac{\calX_{2N,2\nn}((\uu^{(1)})^{\circ 2},\dots, (\uu^{(d)})^{\circ 2})}{(2\nn)!}\]
stated in Theorem~\ref{thm:chi-SoS-decom}. Note that
\begin{align*}
    &\calX_{N, \nn}(\uu^{(1)},\dots, \uu^{(d)})^2\\
    &= \left\langle \bigotimes_{j=1}^d \Phi_{\uu^{(j)}}, \Psi_{N, \nn} \right\rangle^2\\
    &= \left\langle \bigotimes_{j=1}^d (\Phi_{\uu^{(j)}} \otimes \Phi_{\uu^{(j)}}), \Psi_{N, \nn}\otimes \Psi_{N, \nn} \right\rangle\\
    &= \left\langle \prod_{j=1}^d \Phi_{\uu^{(j)}}(x_j^{(1)},y_j^{(1)})\Phi_{\uu^{(j)}}(x_j^{(2)},y_j^{(2)}), \Psi_{N, \nn}(\xx^{(1)},\yy^{(1)})\Psi_{N, \nn}(\xx^{(2)},\yy^{(2)}) \right\rangle,
\end{align*}
where $\bigotimes_{j=1}^d (\Phi_{\uu^{(j)}} \otimes \Phi_{\uu^{(j)}}) \in \calV_{\nn}$ and $\Psi_{N, \nn} \otimes \Psi_{N, \nn} \in \calW_{\nn} \otimes \calW_{\nn}$. We will apply Theorem~\ref{thm:inner-product-decom-multi} to decompose $\calX_{N, \nn}(\uu^{(1)},\dots, \uu^{(d)})^2$, and hence need to understand the action of $\tau_{\kk}$ on $\bigotimes_{j=1}^d (\Phi_{\uu^{(j)}} \otimes \Phi_{\uu^{(j)}})$ and $\Psi_{N, \nn}\otimes \Psi_{N, \nn}$.

\subsection{\texorpdfstring{$\tau_{\kk}$}{$\tau_k$} on $\Phi$-Polynomials}

We will use the following transvectant identity for $\Phi_{\uu} \otimes \Phi_{\uu} \in \Sym^2(\calW_n)$.
\begin{proposition}[{\cite[Proposition~3.7]{kunisky2026inequalities}}]
    For $\uu \in \bR^n$ and $0 \le k \le \lfloor n/2\rfloor$,
    \begin{align*}
        \calR \Omega^{2k}(\Phi_{\uu} \otimes \Phi_{\uu}) = (-1)^k \frac{(2k)!(n-k)!}{(n-2k)!} \sum_{\substack{I \subseteq [n]:\\ |I| = n-2k} } \Phi_{\uu_I}(x,y)^2 \Delta_{[n]\setminus I}(\uu).
    \end{align*}
\end{proposition}

Recall $\tau_{\kk} = \calR \prod_{i=1}^d \Omega_i^{k_i}: \calW_{\nn} \otimes \calW_{\nn} \to \calW_{2\nn - 2\kk}$. Applying the above proposition to each of the $d$ tensor components of $\bigotimes_{j=1}^d (\Phi_{\uu^{(j)}} \otimes \Phi_{\uu^{(j)}})$ gives the following formula. 
\begin{proposition} \label{prop:tau-phi}
    Let $d \ge 1$ and $\nn = (n_1, \dots, n_d) \in \bN^d$. Let $\uu^{(j)} \in \bR^{n_j}$ for $1\le j \le d$. For $\kk = (k_1, \dots, k_d) \in \bN^d$ such that $\zzero \le 2\kk \le \nn$, we have
    \begin{align*}
        \tau_{2\kk}\left(\bigotimes_{j=1}^d (\Phi_{\uu^{(j)}} \otimes \Phi_{\uu^{(j)}})\right) = (-1)^{|\kk|} \frac{(2\kk)!(\nn-\kk)!}{(\nn-2\kk)!} \sum_{\substack{I_j \subseteq [n_j],\\ |I_j| = n_j - 2k_j,\\ 1\le j \le d } } \left(\bigotimes_{j=1}^d \Phi_{\uu^{(j)}_{I_j}}\right)^2 \prod_{j=1}^d \Delta_{[n_j] \setminus I_j}(\uu^{(j)}).
    \end{align*}
\end{proposition}

\subsection{\texorpdfstring{$\tau_{\kk}$}{$\tau_k$} on $\Psi$-Polynomials}

We first note that $\Psi$-polynomials take a particularly nice form when we specialize all the $\yy$ variables to $1$.

\begin{proposition} \label{prop:psi-x-1}
    Let $d \ge 1$, $\nn = (n_1, \dots, n_d) \in \bN^d$, and $N \in \bN$ satisfy that $N\oone \le \nn$. Then,
    \[\Psi_{N,\nn}(\xx, \oone) = (-1)^N \left(\sum_{j=1}^d x_j\right)^N.\]
\end{proposition}

\begin{proof}
    By the multinomial theorem,
    \begin{align*}
        \Psi_{N,\nn}(\xx, \oone) &= (-1)^N \sum_{\substack{\tt = (t_1, \dots, t_d) \in \bN^d:\\ |\tt| = N } } \binom{N}{t_1, \dots, t_d} \prod_{j=1}^d x_j^{t_j} = (-1)^N \left(\sum_{j=1}^d x_j\right)^N.
    \end{align*}
\end{proof}

The following proposition gives a way to exchange the order between applying $\tau_{\kk}$ and specializing $\yy$ variables to $1$.
\begin{proposition} \label{prop:evaluate-x-1}
    Let $d \ge 1$, $\nn = (n_1, \dots, n_d) \in \bN^d$, and $\kk = (k_1, \dots, k_d) \in \bN^d$ such that $\zzero \le \kk \le \nn$. For $F, G \in \calW_{\nn}$, define $\hat{F}, \hat{G} \in \bR[\xx]$ by
    \begin{align*}
        \hat{F}(\xx) \colonequals F(\xx, \oone) \quad \text{ and } \quad \hat{G}(\xx) \colonequals G(\xx, \oone).
    \end{align*}
    For $\tt = (t_1, \dots, t_d) \in \bN^d$, we denote
    \begin{align*}
        \partial_{\xx}^{\tt} \colonequals \prod_{j=1}^d \partial_{x_j}^{t_j}.
    \end{align*}
    Then,
    \begin{align*}
        (\tau_{\kk}(F \otimes G))(\xx, \oone) = \sum_{0 \le \tt \le \kk} (-1)^{|\tt|} \binom{\kk}{\tt} \frac{(\nn - \kk + \tt)!(\nn - \tt)!}{((\nn - \kk)!)^2} \left(\partial_{\xx}^{\kk - \tt} \hat{F}(\xx)\right)\left(\partial_{\xx}^{\tt} \hat{G}(\xx)\right).
    \end{align*}
\end{proposition}

\begin{proof}
    Note that both sides are bilinear in $F$ and $G$. Thus, it suffices to establish the identity for monomials $F$ and $G$. Suppose $F = \xx^{\rr}\yy^{\nn - \rr}, G = \xx^{\ss} \yy^{\nn - \ss} \in \calW_{\nn}$ where $\zzero \le \rr, \ss \le \nn$. Then,
    \begin{align*}
        &\tau_{\kk}(F \otimes G)\\
        &= \calR \prod_{j=1}^d \Omega_j^{k_j} (F \otimes G)\\
        &= \calR \sum_{0 \le \tt \le \kk} (-1)^{|\tt|} \binom{\kk}{\tt} \partial_{\xx^{(1)}}^{\kk - \tt} \partial_{\yy^{(1)}}^{\tt} \partial_{\xx^{(2)}}^{\tt}\partial_{\yy^{(2)}}^{\kk - \tt} (\xx^{(1)})^{\rr}(\yy^{(1)})^{\nn - \rr} (\xx^{(2)})^{\ss} (\yy^{(2)})^{\nn - \ss}\\
        &= \xx^{\rr + \ss - \kk} \yy^{2\nn - \rr - \ss - \kk} \sum_{\substack{\zzero \le \tt \le \kk:\\ \kk - \tt \le \min(\rr, \nn - \ss),\\\tt \le \min(\ss, \nn - \rr) }} (-1)^{|\tt|} \binom{\kk}{\tt}\frac{\rr! \ss! (\nn - \rr)!(\nn - \ss)!}{(\rr - \kk + \tt)!(\ss - \tt)!(\nn - \rr - \tt)!(\nn - \kk - \ss + \tt)!}.
    \end{align*}
    Evaluating at $(\xx, \oone)$, we get
    \begin{align*}
        &\tau_{\kk}(F \otimes G)(\xx, \oone)\\
        &= \xx^{\rr + \ss - \kk}\frac{\rr! \ss! (\nn - \rr)!(\nn - \ss)!}{((\nn - \kk)!)^2} \sum_{\zzero \le \tt \le \kk} (-1)^{|\tt|} \binom{\kk}{\tt}\binom{\nn - \kk}{\ss - \tt} \binom{\nn - \kk}{\rr - \kk + \tt}. \numberthis \label{eq:x-1-LHS}
    \end{align*}

    On the other hand, since $\hat{F} = \xx^{\rr}$ and $\hat{G} = \xx^{\ss}$, we have
    \begin{align*}
        &\sum_{0 \le \tt \le \kk} (-1)^{|\tt|} \binom{\kk}{\tt} \frac{(\nn - \kk + \tt)!(\nn - \tt)!}{((\nn - \kk)!)^2} \left(\partial_{\xx}^{\kk - \tt} \xx^{\rr}\right)\left(\partial_{\xx}^{\tt} \xx^{\ss}\right)\\
        &= \xx^{\rr + \ss - \kk}\frac{\rr! \ss! (\nn - \rr)!(\nn - \ss)!}{((\nn - \kk)!)^2} \sum_{\zzero \le \tt \le \kk} (-1)^{|\tt|} \binom{\kk}{\tt} \binom{\nn - \tt}{\ss - \tt} \binom{\nn - \kk + \tt}{\rr - \kk + \tt}. \numberthis \label{eq:x-1-RHS}
    \end{align*}

    Now we note that \eqref{eq:x-1-LHS} equals \eqref{eq:x-1-RHS}, by considering the coefficient of $\uu^{\ss} \vv^{\rr} = \prod_{j=1}^d u_j^{s_j} v_j^{r_j}$ in the polynomial $\prod_{j=1}^d (v_j - u_j)^{k_j} (1 + u_j)^{n_j - k_j} (1 + v_j)^{n_j - k_j}$:
    \begin{align*}
        &\sum_{\zzero \le \tt \le \kk} (-1)^{|\tt|} \binom{\kk}{\tt}\binom{\nn - \kk}{\ss - \tt} \binom{\nn - \kk}{\rr - \kk + \tt}\\
        &= \left[\uu^{\ss} \vv^{\rr}\right] \prod_{j=1}^d (v_j - u_j)^{k_j} (1 + u_j)^{n_j - k_j} (1 + v_j)^{n_j - k_j}\\
        &= \left[\uu^{\ss} \vv^{\rr}\right] \prod_{j=1}^d ((1 + u_j)v_j - (1 + v_j)u_j)^{k_j} (1 + u_j)^{n_j - k_j} (1 + v_j)^{n_j - k_j}\\
        &= \left[\uu^{\ss} \vv^{\rr}\right] \sum_{\zzero \le \tt \le \kk} (-1)^{|\tt|} \binom{\kk}{\tt} \prod_{j=1}^d u_j^{t_j} v_j^{k_j - t_j} (1 + u_j)^{n_j - t_j} (1 + v_j)^{n_j - k_j + t_j}\\
        &= \sum_{\zzero \le \tt \le \kk} (-1)^{|\tt|} \binom{\kk}{\tt} \binom{\nn - \tt}{\ss - \tt} \binom{\nn - \kk + \tt}{\rr -\kk + \tt}.
    \end{align*}

    Since the identity
    \begin{align*}
        (\tau_{\kk}(F \otimes G))(\xx, \oone) = \sum_{0 \le \tt \le \kk} (-1)^{|\tt|} \binom{\kk}{\tt} \frac{(\nn - \kk + \tt)!(\nn - \tt)!}{((\nn - \kk)!)^2} \left(\partial_{\xx}^{\kk - \tt} \hat{F}(\xx)\right)\left(\partial_{\xx}^{\tt} \hat{G}(\xx)\right)
    \end{align*}
    holds for monomials $F$ and $G$, it holds for all $F, G \in \calW_{\nn}$.
\end{proof}

\begin{proposition} \label{prop:tau-psi}
    Let $d \ge 1$, $\nn = (n_1, \dots, n_d) \in \bN^d$, and $N \in \bN$ satisfy that $N\oone \le \nn$. For $\kk \in \bN^d$ such that $\zzero \le 2\kk \le \nn$, define
    \begin{align}
        A_{N, \nn, \kk} \colonequals \frac{(N!)^2}{((\nn - 2\kk)!)^2}\sum_{\substack{\zzero \le \tt \le 2\kk:\\ 2|\kk| - N \le |\tt| \le N } } \frac{(-1)^{|\tt|}}{(N - |\tt|)!(N - 2|\kk| + |\tt|)!} \cdot \binom{2\kk}{\tt} (\nn-\tt)!(\nn - 2\kk+\tt)!. \label{eq:A-def}
    \end{align}
    The following holds for $\kk \in \bN^d$ such that $\zzero \le 2\kk \le \nn$:
    \begin{itemize}
        \item If $\kk \in \calK_{N, \nn}$, we have
    \begin{align*}
        \tau_{2\kk}(\Psi_{N, \nn} \otimes \Psi_{N, \nn}) = A_{N,\nn,\kk}\cdot \Psi_{2N - 2|\kk|, 2\nn - 4\kk}.
    \end{align*}
        \item If $\kk \not\in \calK_{N,\nn}$, we have
    \[\tau_{2\kk}(\Psi_{N, \nn} \otimes \Psi_{N, \nn}) = 0 \qquad \text{ and } \qquad A_{N,\nn,\kk} = 0.\]
    \end{itemize}
\end{proposition}

\begin{proof}
    Note that $\tau_{2\kk}(\Psi_{N,\nn} \otimes \Psi_{N,\nn}) \in \calW_{2\nn - 4\kk}$. Let us denote
    \begin{align*}
        \tau_{2\kk}(\Psi_{N,\nn} \otimes \Psi_{N,\nn}) = \sum_{\zzero \le \ss \le 2\nn - 4\kk} a_{\ss} \xx^{\ss} \yy^{2\nn - 4\kk - \ss}.
    \end{align*}
    Then,
    \begin{align}
        \tau_{2\kk}(\Psi_{N,\nn} \otimes \Psi_{N,\nn})(\xx, \oone) = \sum_{\zzero \le \ss \le 2\nn - 4\kk} a_{\ss} \xx^{\ss}. \label{eq:tau-first}
    \end{align}
    
    By Proposition~\ref{prop:evaluate-x-1},
    \begin{align*}
        &\tau_{2\kk}(\Psi_{N,\nn} \otimes \Psi_{N,\nn})(\xx, \oone)\\
        &= \sum_{0 \le \tt \le 2\kk} (-1)^{|\tt|} \binom{2\kk}{\tt} \frac{(\nn - 2\kk + \tt)!(\nn - \tt)!}{((\nn - 2\kk)!)^2} \left(\partial_{\xx}^{2\kk - \tt} \Psi_{N,\nn}(\xx, \oone)\right)\left(\partial_{\xx}^{\tt} \Psi_{N,\nn}(\xx, \oone)\right)
    \intertext{Since $\Psi_{N,\nn}(\xx, \oone) = (-1)^N \left(\sum_{j=1}^d x_j\right)^N$ by Proposition~\ref{prop:psi-x-1}, we get}
        &= \sum_{\substack{0 \le \tt \le 2\kk:\\ 2|\kk| - N\le |\tt| \le N}} (-1)^{|\tt|} \binom{2\kk}{\tt} \frac{(\nn - 2\kk + \tt)!(\nn - \tt)!}{((\nn - 2\kk)!)^2}  \left(\partial_{\xx}^{2\kk - \tt} \left(\sum_{j=1}^d x_j\right)^{N}\right)\left(\partial_{\xx}^{\tt} \left(\sum_{j=1}^d x_j\right)^{N}\right)
    \end{align*}
    If $|\kk| \le N$, we have
    \begin{align*}
        &\tau_{2\kk}(\Psi_{N,\nn} \otimes \Psi_{N,\nn})(\xx, \oone)\\
        &= \sum_{\substack{0 \le \tt \le 2\kk:\\ 2|\kk| - N\le |\tt| \le N}} (-1)^{|\tt|} \binom{2\kk}{\tt} \frac{(\nn - 2\kk + \tt)!(\nn - \tt)!}{((\nn - 2\kk)!)^2} \cdot\frac{(N!)^2}{(N-2|\kk| + |\tt|)!(N - |\tt|)!} \left(\sum_{j=1}^d x_j\right)^{2N - 2|\kk|}\\
        &= A_{N, \nn, \kk}\left(\sum_{j=1}^d x_j\right)^{2N - 2|\kk|}. \numberthis \label{eq:tau-second}
    \end{align*}
    If $|\kk| > N$, then either $\partial_{\xx}^{2\kk - \tt} \left(\sum_{j=1}^d x_j\right)^{N} = 0$ or $\partial_{\xx}^{\tt} \left(\sum_{j=1}^d x_j\right)^{N} = 0$, and we get 
    \begin{align*}
        \tau_{2\kk}(\Psi_{N,\nn} \otimes \Psi_{N,\nn})(\xx, \oone) = 0.
    \end{align*}

    Comparing the coefficients in \eqref{eq:tau-first} and \eqref{eq:tau-second}, we see that
    \begin{align*}
        a_{\ss} = A_{N, \nn, \kk} \binom{2N - 2|\kk|}{\ss} \cdot \One\{|\ss| = 2N - 2|\kk|\}, \quad \text{ for } \zzero \le \ss \le 2\nn - 4\kk.
    \end{align*}
    If $N - |\kk| > n_j - 2k_j$ for some $1\le j \le d$, then it must hold that $A_{N, \nn, \kk} = 0$, as otherwise \eqref{eq:tau-second} would contain  some monomial whose degree in $x_j$ is more than $2n_j -4k_j$, contradicting that $\tau_{2\kk}(\Psi_{N,\nn} \otimes \Psi_{N,\nn}) \in \calW_{2\nn - 4\kk}$. 
    
    We therefore conclude that for $\kk \in \bN^d$ such that $\zzero \le 2\kk \le \nn$:
    \begin{itemize}
        \item If $|\kk| \le N$ and $(N - |\kk|)\oone \le \nn - 2\kk$, i.e., $\kk \in \calK_{N, \nn}$, then 
    \begin{align*}
        \tau_{2\kk}(\Psi_{N,\nn} \otimes \Psi_{N,\nn}) &= A_{N, \nn, \kk} \sum_{\substack{\zzero \le \ss \le 2\nn - 4\kk: \\ |\ss| = 2N - 2|\kk|}}\binom{2N - 2|\kk|}{\ss} \xx^{\ss} \yy^{2\nn - 4\kk - \ss}\\
        &= A_{N, \nn, \kk} \cdot \Psi_{2N-2|\kk|, 2\nn-4\kk}.
    \end{align*}
        \item If $|\kk| > N$ or $(N - |\kk|)\oone \not\le \nn - 2\kk$, i.e., $\kk \not\in \calK_{N, \nn}$, then 
    \[\tau_{2\kk}(\Psi_{N, \nn} \otimes \Psi_{N, \nn}) = 0 \qquad \text{ and } \qquad A_{N,\nn,\kk} = 0.\]
    \end{itemize}
\end{proof}

    \subsection{Combinatorial Identities}

    We record a list of combinatorial identities that we will use.

    \begin{lemma} \label{lem:C-V}
        Let $m,n,r \in \bN$. Then,
        \begin{align*}
            \binom{m+n}{r} = \sum_{k=0}^r \binom{m}{k}\binom{n}{r-k}.
        \end{align*}
    \end{lemma}

    The identity above is a special case of the Chu-Vandermonde identity \cite[Corollary~2.2.3]{andrews1999special} below, obtained by setting $a = -m$ and $b = -n$.
    \begin{lemma}[Chu-Vandermonde]\label{lem:C-V-complex}
        Let $r \in \bN$, and $a,b \in \bC$. Then,
        \begin{align*}
            (a+b)^{(r)} = \sum_{k=0}^r \binom{r}{k} a^{(k)}b^{(r-k)}.
        \end{align*}
    \end{lemma}

    \begin{lemma} \label{lem:P-S}
        Let $m,t,s \in \bN$ satisfy that $0 \le s \le 2t \le m$. Then,
        \begin{align*}
            \sum_{\ell = 0}^{\min(s,t)} (-1)^{\ell} \binom{t}{\ell}\binom{2t - 2\ell}{s-\ell} \frac{(m - t- \ell)!(m - \ell)!}{(2m-2t-2\ell+1)!} = (-1)^s \binom{2t}{s} \frac{(m-t)!(m-s)!(m-2t+s)!}{(2m-2t+1)!(m-2t)!}.
        \end{align*}
    \end{lemma}

    The identity above follows from rewriting the Pfaff–Saalsch\"{u}tz identity \cite[Theorem~2.2.6]{andrews1999special} below using factorials, by specializing the parameters to $a = t - m - \frac{1}{2}$, $b = s - 2t$, $c = -m$, and $d = s$.

    \begin{lemma}[Pfaff–Saalsch\"{u}tz] \label{lem:P-F-complex}
        Let $d \in \bN$, and $a,b,c\in \bC$ satisfy $c^{(d)}(c-a-b)^{(d)} \ne 0$. Then,
        \begin{align*}
            {}_3F_2\begin{pmatrix}
        \begin{array}{ccc}
             a &b & -d  \\
             &c &1{+}a{+}b{-}c{-}d
        \end{array};  1
    \end{pmatrix} = \frac{(c-a)^{(d)}(c-b)^{(d)}}{c^{(d)}(c-a-b)^{(d)}},
        \end{align*}
        where the generalized hypergeometric series ${}_3F_2$ is defined as
        \begin{align*}
            {}_3F_2\begin{pmatrix}
        \begin{array}{ccc}
             a_1&a_2&-m  \\
             &b_1&b_2
        \end{array};  z
    \end{pmatrix} \colonequals \sum_{t=0}^m \frac{a_1^{(t)} a_2^{(t)}(-m)^{(t)}}{b_1^{(t)} b_2^{(t)}}\cdot\frac{z^t}{t!}
        \end{align*}
        when $m \in \bN$ and the denominators in the sum are nonzero.
    \end{lemma}

    Next we show a few simplifications of sums that later appear in the proof.
    \begin{proposition}\label{prop:sum-s-simplify}
        Let $N \in \bN$ and $\tt, \nn \in \bN^d$ satisfy that $2\tt \le \nn$, $|\tt| \le N$, and $N\oone \le \nn$. Then,
        \begin{align*}
            &\sum_{\zzero \le \ss \le 2\tt } (-1)^{|\ss|}\binom{2\tt}{\ss} \binom{2N-2|\tt|}{N-|\ss|} (\nn-\ss)!(\nn - 2\tt+\ss)!\\
            &= \frac{(\nn - 2\tt)!(2\nn-2\tt+\oone)!}{(\nn - \tt)!} \sum_{\zzero \le \eell \le \tt} (-1)^{|\eell|} \binom{\tt}{\eell} \binom{2N-2|\eell|}{N-|\eell|} \frac{(\nn - \tt - \eell)!(\nn - \eell)!}{(2\nn - 2\tt - 2\eell + \oone)!}.
        \end{align*}
    \end{proposition}

    \begin{proof}
        Applying Lemma~\ref{lem:P-S} coordinate-wise to each $(n_j, t_j, s_j)$ for $1\le j \le d$, we get
        \begin{align*}
            &\sum_{\zzero \le \ss \le 2\tt } (-1)^{|\ss|}\binom{2\tt}{\ss} \binom{2N-2|\tt|}{N-|\ss|} (\nn-\ss)!(\nn - 2\tt+\ss)!\\
            &= \sum_{\zzero \le \ss \le 2\tt } \binom{2N-2|\tt|}{N-|\ss|} \frac{(2\nn - 2\tt + \oone)!(\nn - 2\tt)!}{(\nn - \tt)!}\\
            &\hspace{0.4in}\cdot\sum_{\zzero \le \eell \le \min(\ss,\tt)} (-1)^{|\eell|} \binom{\tt}{\eell} \binom{2\tt - 2\eell}{\ss - \eell} \frac{(\nn - \tt - \eell)!(\nn - \eell)!}{(2\nn - 2\tt - 2\eell + \oone)!}
            \intertext{Next, we switch the summation order between $\ss$ and $\eell$.}
            &= \frac{(2\nn - 2\tt + \oone)!(\nn - 2\tt)!}{(\nn - \tt)!}\sum_{\zzero \le \eell \le \tt} (-1)^{|\eell|} \binom{\tt}{\eell}  \frac{(\nn - \tt - \eell)!(\nn - \eell)!}{(2\nn - 2\tt - 2\eell + \oone)!} \\
            &\hspace{0.4in} \cdot\sum_{\eell \le \ss \le 2\tt} \binom{2N-2|\tt|}{N-|\ss|} \prod_{j=1}^d\binom{2t_j - 2\ell_j}{s_j - \ell_j}
            \intertext{Note that by Lemma~\ref{lem:C-V}, for fixed $s_2, \dots, s_d$, $\sum_{s_1} \binom{2N - 2|\tt|}{N - |\ss|} \binom{2t_1 - 2\ell_1}{s_1 - \ell_1} = \binom{2N - 2\ell_1 - 2\sum_{j=2}^d t_j}{N - \ell_1 - \sum_{j=2}^d s_j}$. Repeatedly applying Lemma~\ref{lem:C-V} for each summation over $s_1, \dots, s_d$, we get}
            &= \frac{(2\nn - 2\tt + \oone)!(\nn - 2\tt)!}{(\nn - \tt)!}\sum_{\zzero \le \eell \le \tt} (-1)^{|\eell|} \binom{\tt}{\eell} \binom{2N - 2|\eell|}{N - |\eell|}  \frac{(\nn - \tt - \eell)!(\nn - \eell)!}{(2\nn - 2\tt - 2\eell + \oone)!} 
        \end{align*}
        as desired.
    \end{proof}

    \begin{proposition} \label{prop:sum-t-simplify}
        Let $\nn, \eell, \qq \in \bN^d$ satisfy that $\eell \le \qq$ and $2\qq \le \nn$. Then,
        \begin{align*}
            &\sum_{\eell \le \tt \le \qq} (-1)^{|\tt|}\binom{\qq}{\tt} \binom{\tt}{\eell} \vprod(2\nn-4\tt+\oone)\frac{(\nn - \tt - \eell)!(\nn - \eell)!(2\nn - 2\tt - 2\qq)!}{(2\nn - 2\tt - 2\eell + \oone)!(\nn - \tt - \qq)!}\\
            &= \begin{cases}
                (-1)^{|\qq|} (\nn - \qq)! & \quad \text{ if } \eell = \qq,\\
                0 & \quad \text{ otherwise}.
            \end{cases}
        \end{align*}
    \end{proposition}

    \begin{proof}
        Note that the sum factorizes across coordinates as
        \begin{align*}
            &\prod_{j=1}^d \sum_{\ell_j \le t_j \le q_j} (-1)^{t_j}\binom{q_j}{t_j} \binom{t_j}{\ell_j} (2n_j-4t_j+1)\frac{(n_j - t_j - \ell_j)!(n_j - \ell_j)!(2n_j - 2t_j - 2q_j)!}{(2n_j - 2t_j - 2\ell_j + 1)!(n_j - t_j - q_j)!}.
        \end{align*}
        Therefore, to prove the identity, it suffices to establish the one-dimensional identity
        \begin{align*}
            &\sum_{\ell \le t \le q} (-1)^{t}\binom{q}{t} \binom{t}{\ell} (2m-4t+1)\frac{(m - t - \ell)!(m - \ell)!(2m - 2t - 2q)!}{(2m - 2t - 2\ell+ 1)!(m - t - q)!}\\
            &= \begin{cases}
                (-1)^{q} (m - q)! & \quad \text{ if } \ell = q,\\
                0 & \quad \text{ otherwise},
            \end{cases}
        \end{align*}
        where $m,\ell,q\in \bN$ satisfy that $\ell \le q\le m/2$.

        For $\ell \le t \le q$, we denote the $t$th summand as
        \begin{align*}
            \zeta_t \colonequals (-1)^{t}\binom{q}{t} \binom{t}{\ell} (2m-4t+1)\frac{(m - t - \ell)!(m - \ell)!(2m - 2t - 2q)!}{(2m - 2t - 2\ell+ 1)!(m - t - q)!}.
        \end{align*}
        Then, for $0 \le h \le q-\ell$, we have
        \begin{align*}
            \frac{\zeta_{\ell + h}}{\zeta_{\ell}} &=  (-1)^h \frac{(q-\ell)!}{(q-\ell-h)!h!}\cdot \frac{2m-4\ell-4h+1}{2m-4\ell+1}\cdot \frac{(m-2\ell -h)!(2m-2\ell-2q-2h)!}{(m-2\ell)!(2m-2\ell-2q)!}\\
            &\hspace{0.4in} \cdot \frac{(2m-4\ell+1)!(m-\ell-q)!}{(2m-4\ell-2h+1)!(m-\ell-q-h)!}
            \intertext{We denote $\Delta \colonequals q - \ell$ and $a \colonequals 2\ell - m - \frac{1}{2}$. Rewriting using rising factorials, we get}
            &= (-1)^h \binom{\Delta}{h} \cdot \frac{a + 2h}{a} \cdot \frac{a^{(h)}}{(a + \Delta + 1)^{(h)}}
            \intertext{Note that $\frac{a + 2h}{a} a^{(h)} = 2\frac{a+h}{a} (a)^{(h)}  - a^{(h)} = 2(a+1)^{(h)} - a^{(h)}$. Thus,}
            &= \binom{\Delta}{h} (2(a+1)^{(h)} - a^{(h)}) \frac{(-a-2\Delta)^{(\Delta-h)}}{(-a-2\Delta)^{(\Delta)}}.
        \end{align*}
        Now we verify the one-dimensional identity
        \begin{align*}
            &\sum_{\ell \le t\le q} \zeta_t\\
            &= \frac{\zeta_{\ell}}{(-a-2\Delta)^{(\Delta)}} \sum_{h = 0}^{\Delta} \binom{\Delta}{h}\left(2 (a+1)^{(h)}(-a-2\Delta)^{(\Delta-h)} - a^{(h)}(-a-2\Delta)^{(\Delta-h)}\right)
            \intertext{By Lemma~\ref{lem:C-V-complex}, we get}
            &= \frac{\zeta_{\ell}}{(-a-2\Delta)^{(\Delta)}}\left(2(1-2\Delta)^{(\Delta)} - (-2\Delta)^{(\Delta)}\right)
            \intertext{Note that if $\Delta \ge 1$, $(-2\Delta)^{(\Delta)}= (-2\Delta)(-2\Delta+1)\dots (-\Delta+1) = 2(-2\Delta+1)\dots (-\Delta+1)(-\Delta) = 2(-2\Delta+1)^{(\Delta)}$ and the difference vanishes. If $\Delta = 0$, the rising factorials all evaluate to $1$. We check when $\ell = q$, $\zeta_{\ell} = (-1)^q (m-q)!$. Thus,}
            &= \begin{cases}
                (-1)^{q} (m - q)! & \quad \text{ if } \ell = q,\\
                0 & \quad \text{ otherwise},
            \end{cases}
        \end{align*}
        concluding the proof.
    \end{proof}

    \subsection{Assembling the Proof of Theorem~\ref{thm:chi-SoS-decom}}

    Fix $d \ge 2$. To prove Theorem~\ref{thm:chi-SoS-decom}, it is enough to show that for every $N \in \bN$ and $\nn = (n_1, \dots, n_d) \in \bN^d$ that satisfy $N\oone \le \nn$,
    \begin{align*}
        &\frac{\calX_{2N,2\nn}((\uu^{(1)})^{\circ 2},\dots, (\uu^{(d)})^{\circ 2})}{(2\nn)!} = \frac{\calX_{N, \nn}(\uu^{(1)},\dots, \uu^{(d)})^2}{(\nn!)^{2}} \\
        &\hspace{0.4in}- \sum_{\substack{\kk = (k_1, \dots, k_d) \in \calK_{N, \nn}:\\ \kk \ne \zzero} } C_{N,\nn,\kk} \sum_{\substack{I_j \subseteq [n_j],\\ |I_j| = n_j-2k_j,\\ 1\le j \le d } } \frac{\calX_{N-|\kk|, \nn - 2\kk}(\uu^{(1)}_{I_1},\dots, \uu^{(d)}_{I_d})^2}{((\nn - 2\kk)!)^2} \prod_{j=1}^d \Delta_{[n_j] \setminus I_j}(\uu^{(j)}), \numberthis\label{eq:sos-decom}
    \end{align*}
    for the coefficients $C_{N,\nn,\kk}$ stated in \eqref{eq:coeff-C}, where $\uu^{(j)} \in \bR^{n_j}$ for $1 \le j \le d$. We prove the decomposition \eqref{eq:sos-decom} by strong induction on $N$.

        When $N = 0$, $\calK_{N, \nn} \setminus \{\zzero\} = \emptyset$. We may verify the base cases $N = 0$ as follows. For $N = 0$ and any $\nn \in \bN^d$, we have
        \begin{align*}
            &\frac{\calX_{0,2\nn}((\uu^{(1)})^{\circ 2},\dots, (\uu^{(d)})^{\circ 2})}{(2\nn)!} = \frac{\left\langle \bigotimes_{j=1}^d \Phi_{\uu^{(j)}}^2, \Psi_{0, 2\nn}(\xx, \yy)\right\rangle}{(2\nn)!}\\
            &= \frac{\left\langle \prod_{j=1}^d \prod_{i=1}^{n_j} (\uu_i^{(j)} x_j + y_j)^2, \yy^{2\nn}\right\rangle}{(2\nn)!} = \frac{(2\nn)!}{(2\nn)!} = \frac{(\nn!)^2}{(\nn !)^2} = \frac{\left\langle \prod_{j=1}^d \prod_{i=1}^{n_j} (\uu_i^{(j)} x_j + y_j), \yy^{\nn}\right\rangle^2}{(\nn!)^2}\\
            &= \frac{\left\langle \bigotimes_{j=1}^d \Phi_{\uu^{(j)}}, \Psi_{0, \nn}(\xx, \yy)\right\rangle^2}{(\nn!)^2} =\frac{\calX_{N, \nn}(\uu^{(1)},\dots, \uu^{(d)})^2}{(\nn!)^{2}}.
        \end{align*}
        
        Now fix $N \ge 1$ and $\nn = (n_1, \dots, n_d) \in \bN^d$ that satisfies $N\oone \le \nn$. Let $\uu^{(j)} \in \bR^{n_j}$ for $1\le j \le d$. Assume that \eqref{eq:sos-decom} holds for all $0 \le N' < N$ and $\nn' \in \bN^d$ such that $N'\oone \le \nn'$. We will show that \eqref{eq:sos-decom} holds for $N$.
        
        By Theorem~\ref{thm:inner-product-decom-multi},
        \begin{align*}
    &\calX_{N, \nn}(\uu^{(1)},\dots, \uu^{(d)})^2\\
    &= \left\langle \bigotimes_{j=1}^d \Phi_{\uu^{(j)}}, \Psi_{N, \nn} \right\rangle^2\\
    &= \left\langle \bigotimes_{j=1}^d (\Phi_{\uu^{(j)}} \otimes \Phi_{\uu^{(j)}}), \Psi_{N, \nn}\otimes \Psi_{N, \nn} \right\rangle\\
    &= \sum_{\substack{\kk \in \bN^d:\\ \zzero \le 2\kk \le \nn} } c_{\nn, \kk} \left\langle \tau_{2\kk}\left(\bigotimes_{j=1}^d (\Phi_{\uu^{(j)}} \otimes \Phi_{\uu^{(j)}})\right), \tau_{2\kk}\left(\Psi_{N, \nn}\otimes \Psi_{N, \nn}\right)\right\rangle
    \intertext{Now we apply Proposition~\ref{prop:tau-phi} and Proposition~\ref{prop:tau-psi} to each side of the inner product and get}
    &= \sum_{\substack{\kk = (k_1, \dots, k_d):\\ \kk \in \calK_{N, \nn} } } c_{\nn, \kk} \Bigg\langle (-1)^{|\kk|} \frac{(2\kk)!(\nn-\kk)!}{(\nn-2\kk)!} \sum_{\substack{I_j \subseteq [n_j],\\ |I_j| = n_j - 2k_j,\\ 1\le j \le d } } \left(\bigotimes_{j=1}^d \Phi_{\uu^{(j)}_{I_j}}\right)^2 \prod_{j=1}^d \Delta_{[n_j] \setminus I_j}(\uu^{(j)}),\\
    &\hspace{0.4in}A_{N, \nn, \kk} \cdot \Psi_{2N-2|\kk|, 2\nn-4\kk}\Bigg\rangle\\
    &= \sum_{\substack{\kk  = (k_1, \dots, k_d):\\ \kk \in \calK_{N, \nn} } } (-1)^{|\kk|} \frac{(2\kk)!(\nn-\kk)!}{(\nn-2\kk)!} c_{\nn, \kk} A_{N,\nn,\kk} \sum_{\substack{I_j \subseteq [n_j],\\ |I_j| = n_j - 2k_j,\\ 1\le j \le d } } \prod_{j=1}^d \Delta_{[n_j] \setminus I_j}(\uu^{(j)})\\
    &\quad \hspace{0.4in} \cdot\calX_{2N-2|\kk|,2\nn - 4\kk}((\uu_{I_1}^{(1)})^{\circ 2},\dots, (\uu_{I_d}^{(d)})^{\circ 2}).
\end{align*}
    For $\kk = \zzero$, the prefactor $(-1)^{|\kk|} \frac{(2\kk)!(\nn-\kk)!}{(\nn-2\kk)!} c_{\nn, \kk} A_{N,\nn,\kk} = \frac{(\nn!)^2}{(2\nn)!}$, since $c_{\nn,\zzero} = \frac{(\nn!)^2}{(2\nn)!}$ and $A_{N,\nn,\zzero} = \frac{(N!)^2}{(\nn!)^2}\cdot \frac{(\nn!)^2}{(N!)^2} = 1$. The expression that comes after the prefactor for $\kk = \zzero$ is $\calX_{2N,2\nn}((\uu^{(1)})^{\circ 2},\dots, (\uu^{(d)})^{\circ 2})$. Rearranging the equation and dividing both sides by $(\nn!)^2$, we get
    \begin{align*}
        & \frac{\calX_{2N,2\nn}((\uu^{(1)})^{\circ 2},\dots, (\uu^{(d)})^{\circ 2})}{(2\nn)!} = \frac{\calX_{N, \nn}(\uu^{(1)},\dots, \uu^{(d)})^2}{(\nn!)^{2}}\\
        &\hspace{0.2in}- \sum_{\substack{\kk = (k_1, \dots, k_d) \in \calK_{N, \nn}:\\ \kk \ne \zzero} } D_{N,\nn,\kk}  \sum_{\substack{I_j \subseteq [n_j],\\ |I_j| = n_j-2k_j,\\ 1\le j \le d } } \left(\prod_{j=1}^d \Delta_{[n_j] \setminus I_j}(\uu^{(j)})\right) \frac{\calX_{2N-2|\kk|, 2\nn - 4\kk}((\uu^{(1)}_{I_1})^{\circ 2},\dots, (\uu^{(d)}_{I_d})^{\circ 2})}{(2\nn - 4\kk)!}, \numberthis \label{eq:chi-first-expansion}
    \end{align*}
    where we denote $D_{N,\nn,\kk} \colonequals (-1)^{|\kk|} \frac{(2\kk)!(\nn-\kk)!(2\nn-4\kk)!}{(\nn!)^2(\nn-2\kk)!} c_{\nn, \kk} A_{N,\nn,\kk}$. Note that for $\kk \in \calK_{N,\nn} \setminus \{\zzero\}$, $N-|\kk| < N$ and $(N-|\kk|)\oone \le \nn - 2\kk$. By the inductive hypothesis, for $\kk \in \calK_{N,\nn} \setminus \{\zzero\}$ and every choice of $I_j \subseteq [n_j]$ such that $|I_j| = n_j - 2k_j$ for $1 \le j \le d$, we have
    \begin{align*}
        &\frac{\calX_{2N-2|\kk|, 2\nn - 4\kk}((\uu^{(1)}_{I_1})^{\circ 2},\dots, (\uu^{(d)}_{I_d})^{\circ 2})}{(2\nn - 4\kk)!} = \frac{\calX_{N-|\kk|, \nn - 2\kk}(\uu^{(1)}_{I_1},\dots, \uu^{(d)}_{I_d})^2}{((\nn-2\kk)!)^{2}} \\
        &\hspace{0.2in}- \sum_{\substack{\eell = (\ell_1, \dots, \ell_d):\\
        \eell \in \calK_{N-|\kk|, \nn-2\kk},\\ \eell \ne \zzero} } C_{N-|\kk|,\nn-2\kk,\eell} \sum_{\substack{I_j' \subseteq I_j,\\ |I_j'| = n_j-2k_j-2\ell_j,\\ 1\le j \le d } } \frac{\calX_{N-|\kk|-|\eell|, \nn - 2\kk - 2\eell}(\uu^{(1)}_{I_1'},\dots, \uu^{(d)}_{I_d'})^2}{((\nn - 2\kk - 2\eell)!)^2} \prod_{j=1}^d \Delta_{I_j \setminus I_j'}(\uu^{(j)}), \numberthis\label{eq:inductive-expansion}
    \end{align*}

    Next, we substitute the summands in \eqref{eq:chi-first-expansion} with \eqref{eq:inductive-expansion} to get
    \begin{align*}
        & \frac{\calX_{2N,2\nn}((\uu^{(1)})^{\circ 2},\dots, (\uu^{(d)})^{\circ 2})}{(2\nn)!} = \frac{\calX_{N, \nn}(\uu^{(1)},\dots, \uu^{(d)})^2}{(\nn!)^{2}} - G_{N,\nn}(\uu^{(1)}, \dots, \uu^{(d)}) + H_{N,\nn}(\uu^{(1)}, \dots, \uu^{(d)}),
    \end{align*}
    where the two parts $G_{N,\nn}$ and $H_{N,\nn}$ are given by
    \begin{align*}
        &G_{N,\nn}(\uu^{(1)}, \dots, \uu^{(d)}) \\
        &\hspace{0.2in}\colonequals \sum_{\substack{\kk = (k_1, \dots, k_d) \in \calK_{N, \nn}:\\ \kk \ne \zzero} } D_{N,\nn,\kk}  \sum_{\substack{I_j \subseteq [n_j],\\ |I_j| = n_j-2k_j,\\ 1\le j \le d } } \left(\prod_{j=1}^d \Delta_{[n_j] \setminus I_j}(\uu^{(j)})\right) \frac{\calX_{N-|\kk|, \nn - 2\kk}((\uu^{(1)}_{I_1}),\dots, (\uu^{(d)}_{I_d}))^2}{((\nn - 2\kk)!)^2},\\
        &H_{N,\nn}(\uu^{(1)}, \dots, \uu^{(d)}) \\
        &\hspace{0.2in}\colonequals \sum_{\substack{\kk = (k_1, \dots, k_d) \in \calK_{N, \nn}:\\ \kk \ne \zzero} }\sum_{\substack{\eell = (\ell_1, \dots, \ell_d):\\
        \eell \in \calK_{N-|\kk|, \nn-2\kk},\\ \eell \ne \zzero} } D_{N,\nn,\kk}C_{N-|\kk|,\nn-2\kk,\eell}  \sum_{\substack{I_j \subseteq [n_j],\\ |I_j| = n_j-2k_j,\\ 1\le j \le d } } \sum_{\substack{I_j' \subseteq I_j,\\ |I_j'| = n_j-2k_j-2\ell_j,\\ 1\le j \le d } }\\
        &\hspace{0.6in}    \left(\prod_{j=1}^d \Delta_{[n_j] \setminus I_j}(\uu^{(j)})\Delta_{I_j \setminus I_j'}(\uu^{(j)})\right) \frac{\calX_{N-|\kk|-|\eell|, \nn - 2\kk - 2\eell}(\uu^{(1)}_{I_1'},\dots, \uu^{(d)}_{I_d'})^2}{((\nn - 2\kk - 2\eell)!)^2}. 
    \end{align*}
    Note that if $\aa \in \calK_{N,\nn}$ and $\bb \in \calK_{N-|\aa|,\nn-2\aa}$, then $\aa + \bb \in \calK_{N,\nn}$. Similarly, if $\aa \in \calK_{N,\nn}$ and $\bb \in \calK_{N,\nn}$ such that $\bb \le \aa$, then $\aa - \bb \in \calK_{N-|\bb|,\nn-2\bb}$. Renaming $\kk \leftarrow \kk + \eell$ and $\tt \leftarrow \kk$, we may further rewrite
    \begin{align*}
        &H_{N,\nn}(\uu^{(1)}, \dots, \uu^{(d)}) \\
        &= \sum_{\substack{\kk = (k_1, \dots, k_d) \in \calK_{N, \nn}:\\ \kk \ne \zzero} }\sum_{\substack{\tt = (t_1, \dots, t_d) \in \calK_{N,\nn}:\\ \tt \le \kk, \tt \ne \zzero, \kk - \tt \ne \zzero} } D_{N,\nn,\tt}C_{N-|\tt|,\nn-2\tt,\kk - \tt}   \sum_{\substack{I_j' \subseteq [n_j],\\ |I_j'| = n_j-2k_j,\\ 1\le j \le d } } \sum_{\substack{I_j \subseteq [n_j],\\I_j \supseteq I_j',\\ |I_j| = n_j-2t_j,\\ 1\le j \le d } }\\
        &\hspace{0.4in}    \left(\prod_{j=1}^d \Delta_{[n_j] \setminus I_j}(\uu^{(j)})\Delta_{I_j \setminus I_j'}(\uu^{(j)})\right) \frac{\calX_{N-|\kk|, \nn - 2\kk}(\uu^{(1)}_{I_1'},\dots, \uu^{(d)}_{I_d'})^2}{((\nn - 2\kk)!)^2}
        \intertext{Recall that $D_{N,\nn,\tt} = (-1)^{|\tt|} \frac{(2\tt)!(\nn-\tt)!(2\nn-4\tt)!}{(\nn!)^2(\nn-2\tt)!} c_{\nn, \tt} A_{N,\nn,\tt}$. By Proposition~\ref{prop:tau-psi}, if $\tt \not\in \calK_{N,\nn}$, then $A_{N,\nn,\tt} = 0$. Hence we may drop the condition that $\tt \in \calK_{N,\nn}$, and extend the definition of $C_{N-|\tt|,\nn-2\tt,\kk-\tt}$ to all $\zzero \le \tt \le \kk$ using \eqref{eq:coeff-C}. By Lemma~\ref{lem:delta-contraction}, we may further collapse the double summation over $I_j' \subseteq I_j \subseteq [n_j]$ and get}
        &= \sum_{\substack{\kk = (k_1, \dots, k_d) \in \calK_{N, \nn}:\\ \kk \ne \zzero} }\sum_{\substack{\zzero \lneq \tt \lneq \kk} } D_{N,\nn,\tt}C_{N-|\tt|,\nn-2\tt,\kk - \tt}   \binom{\kk}{\tt}\sum_{\substack{I_j \subseteq [n_j],\\ |I_j| = n_j-2k_j,\\ 1\le j \le d } } \left(\prod_{j=1}^d \Delta_{[n_j] \setminus I_j}(\uu^{(j)})\right) \\
        &\hspace{0.4in}  \cdot\frac{\calX_{N-|\kk|, \nn - 2\kk}(\uu^{(1)}_{I_1},\dots, \uu^{(d)}_{I_d})^2}{((\nn - 2\kk)!)^2}.
    \end{align*}
    Therefore,
    \begin{align*}
        &\hspace{-0.2in}\frac{\calX_{2N,2\nn}((\uu^{(1)})^{\circ 2},\dots, (\uu^{(d)})^{\circ 2})}{(2\nn)!} - \frac{\calX_{N, \nn}(\uu^{(1)},\dots, \uu^{(d)})^2}{(\nn!)^{2}}\\
        &= -\sum_{\substack{\kk = (k_1, \dots, k_d) \in \calK_{N, \nn}:\\ \kk \ne \zzero} } \left(D_{N,\nn,\kk} - \sum_{\substack{\zzero \lneq \tt \lneq \kk} } D_{N,\nn,\tt}C_{N-|\tt|,\nn-2\tt,\kk - \tt}   \binom{\kk}{\tt}\right)\\
        &\hspace{0.4in}\cdot\sum_{\substack{I_j \subseteq [n_j],\\ |I_j| = n_j-2k_j,\\ 1\le j \le d } } \left(\prod_{j=1}^d \Delta_{[n_j] \setminus I_j}(\uu^{(j)})\right) \frac{\calX_{N-|\kk|, \nn - 2\kk}((\uu^{(1)}_{I_1}),\dots, (\uu^{(d)}_{I_d}))^2}{((\nn - 2\kk)!)^2}.
    \end{align*}
    To prove that \eqref{eq:sos-decom} holds for $N$, it suffices to verify that for any $\kk \in \calK_{N,\nn} \setminus \{\zzero\}$,
    \begin{align*}
        C_{N,\nn,\kk} = D_{N,\nn,\kk} - \sum_{\substack{\zzero \lneq \tt \lneq \kk} } D_{N,\nn,\tt}C_{N-|\tt|,\nn-2\tt,\kk - \tt}   \binom{\kk}{\tt}. \numberthis \label{eq:coeff-recursion-identity}
    \end{align*}

    Recall that for $\kk \in \calK_{N,\nn} \setminus \{\zzero\}$, $C_{N,\nn,\kk}$ are given in \eqref{eq:coeff-C} by
    \begin{align*}
        C_{N,\nn,\kk} = \frac{(2N)!}{((N - |\kk|)!)^2 (2\nn)! } \sum_{\zzero \le \tt \le \kk} (-1)^{|\kk| - |\tt| + 1} \frac{((N-|\tt|)!)^2}{(2N-2|\tt|)!} B_{\nn,\kk}(\tt),
    \end{align*}
    where
    \begin{align*}
        B_{\nn,\kk}(\tt) = \binom{\kk}{\tt} \frac{(\nn-2\kk)!(\nn-2\kk+\oone)!(2\nn-2\tt)!}{(\nn-\tt)!(\nn-\kk-\tt+\oone)!}, \quad \text{ for } \zzero \le \tt \le \kk,
    \end{align*}
    and for $\kk \in \bN^d$ such that $\zzero \lneq 2\kk \le \nn$, $D_{N,\nn,\kk}$ are given by
    \begin{align*}
        D_{N,\nn,\kk} = (-1)^{|\kk|} \frac{(2\kk)!(\nn-\kk)!(2\nn-4\kk)!}{(\nn!)^2(\nn-2\kk)!} c_{\nn, \kk} A_{N,\nn,\kk},
    \end{align*}
    where $c_{\nn,\kk}$ are given in Theorem~\ref{thm:inner-product-decom-multi} and $A_{N,\nn,\kk}$ are given in \eqref{eq:A-def} by
    \begin{align*}
        c_{\nn,\kk}&= \frac{\vprod(2\nn-4\kk+\oone)((\nn-2\kk)!)^2}{(2\kk)!(2\nn-2\kk+\oone)!},\\
        A_{N,\nn,\kk} &= \frac{(N!)^2}{((\nn - 2\kk)!)^2}\sum_{\substack{\zzero \le \tt \le 2\kk:\\ 2|\kk| - N \le |\tt| \le N } } \frac{(-1)^{|\tt|}}{(N - |\tt|)!(N - 2|\kk| + |\tt|)!} \cdot \binom{2\kk}{\tt} (\nn-\tt)!(\nn - 2\kk+\tt)!.
    \end{align*}
    Using these expressions, we may extend the definitions of $C_{N,\nn,\kk}$ and $D_{N,\nn,\kk}$ to $\kk = \zzero$ by setting
    \begin{align*}
        C_{N,\nn, \zzero} = -1 \qquad\text{ and }\qquad D_{N,\nn, \zzero} = 1. 
    \end{align*}
    \eqref{eq:coeff-recursion-identity} is then equivalent to the following identity:
    \begin{align*}
        \sum_{\substack{\zzero \le \tt \le \kk} } D_{N,\nn,\tt}C_{N-|\tt|,\nn-2\tt,\kk - \tt}   \binom{\kk}{\tt} = 0. \numberthis \label{eq:coeff-recursion-identity-rewrite}
    \end{align*}

    Plugging in the expressions for $D_{N,\nn,\tt}$ and $C_{N-|\tt|,\nn-2\tt,\kk-\tt}$, the left hand side of \eqref{eq:coeff-recursion-identity-rewrite} is
    \begin{align*}
        &\sum_{\substack{\zzero \le \tt \le \kk} } D_{N,\nn,\tt}C_{N-|\tt|,\nn-2\tt,\kk - \tt}   \binom{\kk}{\tt}\\
        &=\sum_{\zzero \le \tt \le \kk} (-1)^{|\tt|} \frac{(2\tt)!(\nn-\tt)!(2\nn-4\tt)!}{(\nn!)^2(\nn-2\tt)!}\cdot \frac{\vprod(2\nn-4\tt+\oone)((\nn-2\tt)!)^2}{(2\tt)!(2\nn-2\tt+\oone)!}  \\
        &\hspace{0.4in} \cdot\frac{(N!)^2}{((\nn - 2\tt)!)^2}\sum_{\substack{\zzero \le \ss \le 2\tt:\\ 2|\tt| - N \le |\ss| \le N } } (-1)^{|\ss|}\binom{2\tt}{\ss}\frac{ (\nn-\ss)!(\nn - 2\tt+\ss)!}{(N - |\ss|)!(N - 2|\tt| + |\ss|)!}\\
        &\hspace{0.6in} \cdot\frac{(2N-2|\tt|)!}{((N - |\kk|)!)^2 (2\nn-4\tt)! } \sum_{\zzero \le \rr \le \kk-\tt} (-1)^{|\kk|-|\tt| - |\rr| + 1} \frac{((N-|\tt|-|\rr|)!)^2}{(2N-2|\tt|-2|\rr|)!}\\
        &\hspace{0.8in} \cdot\binom{\kk-\tt}{\rr} \frac{(\nn-2\kk)!(\nn-2\kk+\oone)!(2\nn-4\tt-2\rr)!}{(\nn-2\tt-\rr)!(\nn-\kk-\tt-\rr+\oone)!}     \binom{\kk}{\tt}\\
        &= (-1)^{|\kk|+1}\frac{(N!)^2(\nn-2\kk)!(\nn-2\kk+\oone)!}{((N-|\kk|)!)^2(\nn!)^2} \\
        &\hspace{0.4in}\cdot\sum_{\zzero \le \tt \le \kk} \binom{\kk}{\tt}\frac{(2N-2|\tt|)!(\nn-\tt)!\vprod(2\nn-4\tt+\oone)}{(\nn-2\tt)!(2\nn -2\tt+\oone)!}\\
        &\hspace{0.6in} \cdot\sum_{\zzero \le \rr \le \kk-\tt} (-1)^{|\rr|} \binom{\kk-\tt}{\rr}\frac{ ((N-|\tt|-|\rr|)!)^2 }{(2N-2|\tt|-2|\rr|)!}\cdot\frac{(2\nn-4\tt-2\rr)!}{(\nn-2\tt-\rr)!(\nn-\kk-\tt-\rr+\oone)!} \\
        &\hspace{0.8in} \cdot\sum_{\substack{\zzero \le \ss \le 2\tt:\\ 2|\tt| - N \le |\ss| \le N } } (-1)^{|\ss|}\binom{2\tt}{\ss}\frac{ (\nn-\ss)!(\nn - 2\tt+\ss)!}{(N - |\ss|)!(N - 2|\tt| + |\ss|)!}
        \intertext{We denote the prefactor that only depends on $N, \nn$, and $\kk$ by $K_{N,\nn,\kk} \colonequals (-1)^{|\kk|+1}\frac{(N!)^2(\nn-2\kk)!(\nn-2\kk+\oone)!}{((N-|\kk|)!)^2(\nn!)^2}$. Renaming $\qq \leftarrow \tt + \rr$ and encoding the range $2|\tt| - N \le |\ss| \le N$ in the last sum using the binomial coefficient $\binom{2N-2|\tt|}{N-|\ss|}$, we get}
        &= K_{N,\nn,\kk} \sum_{\zzero \le \tt \le \kk} \binom{\kk}{\tt}\frac{(\nn-\tt)!\vprod(2\nn-4\tt+\oone)}{(\nn-2\tt)!(2\nn -2\tt+\oone)!} \\
        &\hspace{0.4in}\cdot\sum_{\tt \le \qq \le \kk} (-1)^{|\qq|-|\tt|} \binom{\kk-\tt}{\qq - \tt} \frac{ ((N-|\qq|)!)^2 }{(2N-2|\qq|)!}\cdot\frac{(2\nn-2\tt-2\qq)!}{(\nn-\tt-\qq)!(\nn-\kk-\qq+\oone)!}\\
        &\hspace{0.6in}\cdot \sum_{\zzero \le \ss \le 2\tt } (-1)^{|\ss|}\binom{2\tt}{\ss} \binom{2N-2|\tt|}{N-|\ss|} (\nn-\ss)!(\nn - 2\tt+\ss)!
        \intertext{Observe that $\binom{\kk}{\tt} \binom{\kk - \tt}{\qq - \tt} = \binom{\kk}{\qq} \binom{\qq}{\tt}$. By Proposition~\ref{prop:sum-s-simplify}, we rewrite the last sum and get}
        &= K_{N,\nn,\kk} \sum_{\zzero \le \tt \le \kk} \frac{(\nn-\tt)!\vprod(2\nn-4\tt+\oone)}{(\nn-2\tt)!(2\nn -2\tt+\oone)!} \\
        &\hspace{0.4in}\cdot\sum_{\tt \le \qq \le \kk} (-1)^{|\qq|-|\tt|} \binom{\kk}{\qq}\binom{\qq}{\tt} \frac{ ((N-|\qq|)!)^2 }{(2N-2|\qq|)!}\cdot\frac{(2\nn-2\tt-2\qq)!}{(\nn-\tt-\qq)!(\nn-\kk-\qq+\oone)!}\\
        &\hspace{0.6in} \cdot\frac{(\nn - 2\tt)!(2\nn-2\tt+\oone)!}{(\nn - \tt)!} \sum_{\zzero \le \eell \le \tt} (-1)^{|\eell|} \binom{\tt}{\eell} \binom{2N-2|\eell|}{N-|\eell|} \frac{(\nn - \tt - \eell)!(\nn - \eell)!}{(2\nn - 2\tt - 2\eell + \oone)!}
        \intertext{Now we switch the order of summation by summing over $\qq$ first, $\eell$ second, and $\tt$ last.}
        &= K_{N,\nn,\kk} \sum_{\zzero \le \qq \le \kk} (-1)^{|\qq|} \binom{\kk}{\qq} \frac{ ((N-|\qq|)!)^2 }{(2N-2|\qq|)!(\nn-\kk-\qq +\oone)!}\\
        &\hspace{0.4in} \cdot\sum_{\zzero \le \eell \le \qq} (-1)^{|\eell|}\binom{2N-2|\eell|}{N-|\eell|} \sum_{\eell \le \tt \le \qq} (-1)^{|\tt|}\binom{\qq}{\tt} \binom{\tt}{\eell} \vprod(2\nn-4\tt+\oone)\\
        &\hspace{0.6in} \cdot\frac{(\nn - \tt - \eell)!(\nn - \eell)!(2\nn - 2\tt - 2\qq)!}{(2\nn - 2\tt - 2\eell + \oone)!(\nn - \tt - \qq)!}
        \intertext{By Proposition~\ref{prop:sum-t-simplify}, the last sum over $\tt$ vanishes whenever $\eell \ne \qq$, and we obtain the simplification}
        &= K_{N,\nn,\kk} \sum_{\zzero \le \qq \le \kk} (-1)^{|\qq|} \binom{\kk}{\qq} \frac{ ((N-|\qq|)!)^2 }{(2N-2|\qq|)!(\nn-\kk-\qq +\oone)!} \\
        &\hspace{0.4in}\cdot(-1)^{|\qq|}\binom{2N-2|\qq|}{N-|\qq|} \cdot(-1)^{|\qq|} (\nn-\qq)!\\
        &= K_{N,\nn,\kk} \prod_{j=1}^d\sum_{0 \le q_j \le k_j} (-1)^{q_j} \binom{k_j}{q_j} \frac{(n_j-q_j)!}{(n_j-k_j-q_j +1)!}\\
        &= K_{N,\nn,\kk} \prod_{j=1}^d\frac{(n_j-k_j)!}{(n_j-k_j+1)!}\sum_{0 \le q_j \le k_j} \binom{k_j}{q_j} (-n_j+k_j-1)^{(q_j)}(n_j-k_j+1)^{(k_j - q_j)}
        \intertext{By Lemma~\ref{lem:C-V-complex}, for $1\le j\le d$, each summation evaluates to $0^{(k_j)}$ which is $0$ whenever $k_j \ge 1$. Since by assumption $\kk \in \calK_{N,\nn} \setminus \{\zzero\}$, at least one of the sums vanishes and we get}
        &= 0.
    \end{align*}
    This verifies the identity \eqref{eq:coeff-recursion-identity-rewrite}, finishing the inductive step.
    
    By induction, the decomposition \eqref{eq:sos-decom} holds for all $N \in \bN$ and $\nn = (n_1, \dots, n_d) \in \bN^d$ that satisfy $N\oone \le \nn$, concluding the proof.

\section{Proof of Theorem~\ref{thm:C-nonnegative}} \label{sec:C-nonnegative}

In this section, we prove that for $N \in \bN$ and $\nn = (n_1, \dots, n_d) \in \bN^d$ that satisfy $N\oone \le \nn$, the coefficients $C_{N,\nn,\kk}$ given in \eqref{eq:coeff-C} are nonnegative for $\kk \in \calK_{N,\nn} \setminus \{\zzero\}$. Our proof will relate $C_{N,\nn,\kk}$ to Jacobi polynomials.

\subsection{Jacobi Polynomials and Their Properties}

\begin{definition}[Jacobi polynomial]
    Let $n \in \bN$ and $\alpha, \beta \in \bC$. The Jacobi polynomial $P_n^{(\alpha,\beta)}$ is defined as
    \begin{align*}
       P_n^{(\alpha,\beta)}(x) \colonequals  \sum_{\ell = 0}^n \frac{(n+\alpha+\beta+1)^{(\ell)}(\alpha + \ell + 1)^{(n-\ell)}}{\ell!(n-\ell)!} \left(\frac{x-1}{2}\right)^{\ell}. 
    \end{align*}
\end{definition}

Jacobi polynomials are a class of well-studied special polynomials with connections to hypergeometric series and orthogonal polynomials. See \cite[Chapter 6]{andrews1999special} for a systematic treatment of Jacobi polynomials. We list a few properties of Jacobi polynomials that we will use. For convenience, we will write $P_{-1}^{(\alpha,\beta)}(x) \colonequals 0$ as the $0$ polynomial.
\begin{lemma}[Recurrence {\cite[Equation (6.4.21) and (6.4.23)]{andrews1999special}}] \label{lem:J-recurrence}
    For $n \in \bN$ and $\alpha, \beta \in \bC$,
    \[(2n+\alpha+\beta + 1) P_n^{(\alpha,\beta)}(x) = (n+\alpha+\beta + 1)P_n^{(\alpha,\beta+1)}(x) + (n+\alpha)P_{n-1}^{(\alpha,\beta+1)}(x).\]
\end{lemma}

\begin{lemma}[Derivative {\cite[Equation (6.3.8)]{andrews1999special}}]\label{lem:J-derivative}
    For $n \in \bN$ and $\alpha, \beta \in \bC,$
    \[\frac{d}{dx} P_n^{(\alpha,\beta)}(x) = \frac{n+\alpha+\beta+1}{2}P_{n-1}^{(\alpha+1,\beta+1)}(x).\]
\end{lemma}

\begin{lemma}[Connection formula {\cite[Theorem 7.1.3]{andrews1999special}}]\label{lem:J-connection}
    For $n \in \bN$ and $\alpha,\beta,\gamma \in \bC$ that satisfy $n = 0$ or $(\alpha + \beta + 2)^{(2n-1)} \ne 0$,
    \[P_n^{(\gamma,\beta)}(x) =  \sum_{\ell = 0}^n  C_{\ell} \cdot P_{\ell}^{(\alpha, \beta)}(x),\]
    where for $0\le \ell \le n$,
    \begin{align*}
        C_{\ell} &= C_{\ell}(n, \alpha, \beta,\gamma) \colonequals \frac{(\beta+\ell+1)^{(n-\ell)}(n+\beta+\gamma+1)^{(\ell)}}{(\alpha+\beta+\ell+1)^{(\ell)}(\alpha+\beta+2\ell+2)^{(n-\ell)}} \cdot\frac{(\gamma - \alpha)^{(n-\ell)}}{(n-\ell)!}.
    \end{align*}
    
\end{lemma}

\begin{lemma}[Jacobi differential equation {\cite[Equation (6.3.9)]{andrews1999special}}]\label{lem:J-DE}
    For $n \in \bN$ and $\alpha, \beta \in \bC$,
    \[(1-x^2) \frac{d^2}{dx^2} P_n^{(\alpha,\beta)}(x) +(\beta-\alpha - (\alpha+\beta+2)x)\frac{d}{dx}P_n^{(\alpha,\beta)}(x) + n(n+\alpha+\beta+1)P_n^{(\alpha,\beta)}(x) = 0. \]
\end{lemma}

The following inversion formula \cite[Theorem 5]{koepf1998representations} expresses $\left(\frac{x-1}{2}\right)^n$ using Jacobi polynomials. 

\begin{lemma}[Inversion formula]\label{lem:J-inversion}
    For $n \in \bN$ and $\alpha,\beta\in \bC$ that satisfy $n = 0$ or $(\alpha + \beta + 2)^{(2n-1)} \ne 0$,
    \begin{align*}
        \left(\frac{x-1}{2}\right)^n &= (-1)^n\sum_{\ell=0}^n \frac{(-n)^{(\ell)}(\alpha + \ell + 1)^{(n-\ell)}}{(\alpha+\beta+\ell+1)^{(\ell)} (\alpha + \beta + 2\ell + 2)^{(n-\ell)}} P_{\ell}^{(\alpha,\beta)}(x).
    \end{align*}
\end{lemma}

\begin{remark}\label{rem:J-basis}
    We note that the condition $n = 0$ or $(\alpha + \beta + 2)^{(2n-1)} \ne 0$ in Lemma~\ref{lem:J-connection} and Lemma~\ref{lem:J-inversion} is exactly the condition that for every $0 \le \ell \le n$, the Jacobi polynomial 
    \begin{align*}
        P_{\ell}^{(\alpha,\beta)}(x) =  \sum_{j = 0}^\ell \frac{(\ell+\alpha+\beta+1)^{(j)}(\alpha + j + 1)^{(\ell-j)}}{j!(\ell-j)!} \left(\frac{x-1}{2}\right)^{j} 
    \end{align*}
    has degree exactly $\ell$, since $(\ell+\alpha+\beta+1)^{(\ell)} \ne 0$.

    In other words, when $n = 0$ or $(\alpha + \beta + 2)^{(2n-1)} \ne 0$, the Jacobi polynomials $\{P_{\ell}^{(\alpha, \beta)}\}_{\ell=0}^n$ form a basis for the space $\bC[x]_n$ of univariate polynomials with degree at most $n$.
\end{remark}

\subsection{Relating \texorpdfstring{$C_{N,\nn,\kk}$}{$C_{N,n,k}$} to Jacobi Polynomials}

Let $D \in \bN$ and $\alpha, \beta \in \bC$. Assume that $D = 0$ or $(\alpha+\beta+2)^{(2D-1)} \ne 0$. Since the Jacobi polynomials $\{P_{\ell}^{(\alpha, \beta)}\}_{\ell=0}^D$ form a basis for the space $\bC[x]_D$ of univariate polynomials with degree at most $D$ by Remark~\ref{rem:J-basis}, any polynomial $f(x) \in \bC[x]_D$ of degree at most $D$ has a unique expansion in $P_{\ell}^{(\alpha, \beta)}$ for $0 \le \ell \le D$. We use the following notation to refer to the coefficients in this unique expansion.

\begin{definition}[Expansion coefficient in Jacobi polynomials]
    Let $D \in \bN$ and $\alpha,\beta \in \bC$ satisfy that $D = 0$ or $(\alpha+\beta+2)^{(2D-1)} \ne 0$. For any polynomial $f(x) \in \bC[x]_D$, we write the unique expansion of $f(x)$ using Jacobi polynomials as
    \begin{align*}
        f(x) = \sum_{\ell = 0}^D \lambda_{\ell}^{(\alpha,\beta)}(f) \cdot P_{\ell}^{(\alpha,\beta)},
    \end{align*}
    where $\lambda_{\ell}^{(\alpha,\beta)}(f) \in \bC$ for $0 \le \ell \le D$.
\end{definition}

Next, we show that for some $\alpha,\beta\in \bR$, the coefficient $C_{N,\nn,\kk}$ naturally arises as the expansion coefficient of the constant polynomial $P_0^{(\alpha, \beta)} = 1$ for some polynomial $f_{N,\nn,\kk}(x) \in \bR[x]$ that is a product of Jacobi polynomials, which we define below. Recall from Theorem~\ref{thm:chi-SoS-decom} that for $N \in \bN$ and $\nn = (n_1, \dots, n_d) \in \bN^d$ that satisfy $N\oone \le \nn$, the set $\calK_{N,\nn}$ is defined as
\begin{align*}
    \calK_{N,\nn} = \{\kk \in \bN^d: 0 \le 2\kk \le \nn, |\kk| \le N, (N - |\kk|)\oone \le \nn - 2\kk\}.
\end{align*}

\begin{definition}
    Fix $d \ge 2$. Let $N \in \bN$ and $\nn = (n_1, \dots, n_d) \in \bN^d$ satisfy that $N\oone \le \nn$. For $\kk \in \calK_{N, \nn} \setminus \{\zzero\}$, define the univariate polynomial
    \begin{align*}
        f_{N,\nn,\kk}(x) \colonequals \prod_{j=1}^d P_{k_j}^{(n_j -2k_j + 1, - \frac{3}{2})}(x),
    \end{align*}
    which has degree $|\kk|$.
\end{definition}

Using the Jacobi inversion formula in Lemma~\ref{lem:J-inversion}, we get the following.
\begin{proposition} \label{prop:C-lambda}
    Fix $d \ge 2$. Let $N \in \bN$ and $\nn = (n_1, \dots, n_d) \in \bN^d$ satisfy that $N\oone \le \nn$. Then, for every $\kk \in \calK_{N, \nn} \setminus \{\zzero\}$,
    \begin{align*}
        \lambda_0^{(N-|\kk|,-\frac{3}{2})}(f_{N,\nn,\kk}) = -\frac{(2N-2|\kk|)!}{(2N)!} \cdot \frac{(2\nn)!(\nn - \kk)!(\nn-\kk+\oone)!}{\kk!(\nn-2\kk)!(\nn-2\kk+\oone)!(2\nn-2\kk)!} \cdot C_{N,\nn,\kk}.
    \end{align*}
\end{proposition}

\begin{proof}
    \begin{align*}
        f_{N,\nn,\kk}(x) &= \prod_{j=1}^d P_{k_j}^{(n_j -2k_j + 1, - \frac{3}{2})}(x)\\
        &= \prod_{j=1}^d \sum_{t_j = 0}^{k_j} \frac{(n_j - k_j + \frac{1}{2})^{(t_j)}(n_j - 2k_j + t_j + 2)^{(k_j-t_j)}}{t_j!(k_j-t_j)!} \left(\frac{x-1}{2}\right)^{t_j}
        \intertext{Note $(n_j - 2k_j + t_j + 2)^{(k_j-t_j)} = \frac{(n_j - k_j + 1)!}{(n_j - 2k_j + t_j + 1)!}$ and that $(n_j - k_j + \frac{1}{2})^{(t_j)} = 2^{-2t_j}\frac{(2n_j - 2k_j + 2t_j)!(n_j-k_j)!}{(n_j -k_j + t_j)!(2n_j - 2k_j)!}$. Thus, we get}
        &= \sum_{\zzero \le \tt \le \kk} 2^{-2|\tt|}\frac{1}{\tt! (\kk - \tt)!}\cdot \frac{(\nn - \kk + \oone)!}{(\nn - 2\kk + \tt + \oone)!} \cdot \frac{(2\nn - 2\kk+ 2\tt)!(\nn - \kk)!}{(\nn - \kk + \tt)!(2\nn-2\kk)!} \left(\frac{x-1}{2}\right)^{|\tt|}\\
        &= \frac{(\nn - \kk + \oone)!(\nn-\kk)!}{\kk!(2\nn-2\kk)!}\sum_{\zzero \le \tt \le \kk} 2^{-2|\tt|}\binom{\kk}{\tt} \frac{(2\nn - 2\kk+ 2\tt)!}{(\nn - 2\kk + \tt + \oone)!(\nn - \kk + \tt)!} \left(\frac{x-1}{2}\right)^{|\tt|}. 
    \end{align*}
    Now we expand the sum in the basis $\{P_{\ell}^{(N-|\kk|, -\frac{3}{2})}(x)\}_{\ell = 0}^{|\kk|}$. By Lemma~\ref{lem:J-inversion}, for any $0 \le s \le |\kk|$,
    \begin{align*}
        \lambda_0^{(N-|\kk|, -\frac{3}{2})} \left(\left(\frac{x-1}{2}\right)^{s}\right) &=  (-1)^s \frac{(N-|\kk|+1)^{(s)}}{(N-|\kk|+\frac{1}{2})^{(s)}}\\
        &= \left(-4\right)^s \frac{(N - |\kk| + s)!}{(N - |\kk|)!} \cdot \frac{(N-|\kk|+s)!(2N-2|\kk|)!}{(2N-2|\kk| + 2s)!(N-|\kk|)!}\\
        &= \left(-4\right)^s \frac{((N-|\kk| + s)!)^2}{(2N-2|\kk| + 2s)!} \cdot \frac{(2N-2|\kk|)!}{((N-|\kk|)!)^2} .
    \end{align*}
    Therefore, the coefficient of $P_0^{(N-|\kk|, -\frac{3}{2})}$ in $f_{N,\nn,\kk}$ is
    \begin{align*}
        &\lambda_0^{(N-|\kk|, -\frac{3}{2})}(f_{N,\nn,\kk}) \\
        &= \frac{(\nn - \kk + \oone)!(\nn-\kk)!}{\kk!(2\nn-2\kk)!}\sum_{\zzero \le \tt \le \kk} 2^{-2|\tt|}\binom{\kk}{\tt} \frac{(2\nn - 2\kk+ 2\tt)!}{(\nn - 2\kk + \tt + \oone)!(\nn - \kk + \tt)!} \lambda_0^{(N-|\kk|, -\frac{3}{2})} \left(\left(\frac{x-1}{2}\right)^{|\tt|}\right)\\
        &= \frac{(2N-2|\kk|)!}{((N - |\kk|)!)^2}\cdot \frac{(\nn - \kk + \oone)!(\nn-\kk)!}{\kk!(2\nn-2\kk)!}\sum_{\zzero \le \tt \le \kk} (-1)^{|\tt|} \binom{\kk}{\tt}\frac{(2\nn - 2\kk+ 2\tt)!}{(\nn - 2\kk + \tt + \oone)!(\nn - \kk + \tt)!}  \\
        &\hspace{0.4in} \cdot  \frac{((N - |\kk| + |\tt|)!)^2}{(2N-2|\kk| + 2|\tt|)!}
        \intertext{Renaming $\tt \leftarrow \kk - \tt$, we get}
        &= \frac{(2N-2|\kk|)!}{((N - |\kk|)!)^2}\cdot \frac{(\nn - \kk + \oone)!(\nn-\kk)!}{\kk!(2\nn-2\kk)!} \\
        &\hspace{0.4in} \cdot \sum_{\zzero \le \tt \le \kk} (-1)^{|\kk| - |\tt|} \frac{((N - |\tt|)!)^2}{(2N-2|\tt|)!}\binom{\kk}{\tt}\cdot \frac{(2\nn - 2\tt)!}{(\nn - \kk - \tt + \oone)!(\nn - \tt)!}. \numberthis \label{eq:constant-coeff-f}
    \end{align*}
    Recall from \eqref{eq:coeff-C} that
    \begin{align*}
        C_{N,\nn,\kk} &= \frac{(2N)!}{((N - |\kk|)!)^2 (2\nn)! } \sum_{\zzero \le \tt \le \kk} (-1)^{|\kk| - |\tt| + 1} \frac{((N-|\tt|)!)^2}{(2N-2|\tt|)!} B_{\nn,\kk}(\tt),\\
        B_{\nn,\kk}(\tt) &= \binom{\kk}{\tt} \frac{(\nn-2\kk)!(\nn-2\kk+\oone)!(2\nn-2\tt)!}{(\nn-\tt)!(\nn-\kk-\tt+\oone)!}.
    \end{align*}

    Comparing \eqref{eq:coeff-C} and \eqref{eq:constant-coeff-f}, we conclude
    \begin{align*}
        \lambda_0^{(N-|\kk|, -\frac{3}{2})}(f_{N,\nn,\kk}) &= - \frac{(2N-2|\kk|)!}{(2N)!} \cdot \frac{(2\nn)!(\nn-\kk)!(\nn-\kk+\oone)!}{\kk!(\nn-2\kk)!(\nn-2\kk+\oone)!(2\nn-2\kk)!} \cdot C_{N,\nn,\kk}.
    \end{align*}
\end{proof}

\subsection{Tools for Proof of Nonnegativity}

Now that we have related $C_{N,\nn,\kk}$ to $\lambda_0^{(N-|\kk|, - \frac{3}{2})}(f_{N,\nn,\kk})$ by Proposition~\ref{prop:C-lambda}, to show $C_{N,\nn,\kk} \ge 0$, it suffices to prove $\lambda_0^{(N-|\kk|, - \frac{3}{2})}(f_{N,\nn,\kk}) \le 0$. Our proof makes use of the following result due to Gasper about linearization of products of Jacobi polynomials.

\begin{theorem}[{\cite{gasper1970linearization}}] \label{thm:gasper}
    Let $\alpha, \beta \in \bR$ satisfy that $\alpha \ge \beta > -1$ and $\alpha + \beta + 1 \ge 0$. Then, for every $m,n\in \bN$, there exist nonnegative real numbers $g_{\ell, m,n}^{(\alpha,\beta)} \ge 0$ for $|m-n| \le \ell \le m+n$ such that
    \begin{align*}
        P_m^{(\alpha, \beta)}(x)P_n^{(\alpha,\beta)}(x) = \sum_{\ell = |m-n|}^{m+n} g_{\ell, m,n}^{(\alpha,\beta)} \cdot P_{\ell}^{(\alpha,\beta)}(x).
    \end{align*}
\end{theorem}

\begin{remark}
    The original statement of Gasper's theorem normalizes the Jacobi polynomials by their values at $1$, i.e.,
    \begin{align*}
        \frac{P_m^{(\alpha, \beta)}(x)}{P_m^{(\alpha, \beta)}(1)}\frac{P_n^{(\alpha,\beta)}(x)}{P_n^{(\alpha, \beta)}(1)} = \sum_{\ell = |m-n|}^{m+n} \Tilde{g}_{\ell, m,n}^{(\alpha,\beta)} \cdot \frac{P_{\ell}^{(\alpha,\beta)}(x)}{P_{\ell}^{(\alpha, \beta)}(1)},
    \end{align*}
    where $\Tilde{g}_{\ell, m,n}^{(\alpha,\beta)} \ge 0$. Since $P_{s}^{(\alpha,\beta)}(1) = \frac{(\alpha+1)^{(s)}}{s!} > 0$ for any $s \in \bN$ as $\alpha > -1$, the assertion of nonnegative coefficients from Gasper's theorem also holds for the unnormalized version above.
\end{remark}

Our plan is to apply Theorem~\ref{thm:gasper} to prove that $\lambda_0^{(N-|\kk|, -\frac{3}{2})}(f_{N,\nn,\kk})$ is nonpositive. Since Theorem~\ref{thm:gasper} does not directly apply to the parameters $(\alpha,\beta) = (N - |\kk|, -\frac{3}{2})$ as $-\frac{3}{2} \le -1$, we will use the Jacobi differential equation in Lemma~\ref{lem:J-DE} to rewrite $\lambda_0^{(N-|\kk|, -\frac{3}{2})}(f_{N,\nn,\kk})$ as the sum of a term that vanishes by Proposition~\ref{prop:J-DE-consequence} below, a term $\lambda_0^{(N-|\kk|, -\frac{3}{2})}((1+x) \cdot \text{expr}_1)$, and a term $\lambda_0^{(N-|\kk|, -\frac{3}{2})}((1-x^2) \cdot \text{expr}_2)$. We will then use Proposition~\ref{prop:one-pm-x} below to evaluate $\lambda_0^{(N-|\kk|, -\frac{3}{2})}((1+x) \cdot \text{expr}_1)$ and $\lambda_0^{(N-|\kk|, -\frac{3}{2})}((1-x^2) \cdot \text{expr}_2)$ using  $\lambda_0^{(N-|\kk|, -\frac{1}{2})}(\text{expr}_1)$ and $\lambda_0^{(N-|\kk|+1, -\frac{1}{2})}(\text{expr}_2)$ for some polynomial expressions $\text{expr}_1$ and $\text{expr}_2$. Finally, using the Jacobi connection formula in Lemma~\ref{lem:J-connection}, the Jacobi recurrence formula in Lemma~\ref{lem:J-recurrence}, and the Jacobi derivative formula in Lemma~\ref{lem:J-derivative}, we may rewrite the polynomial $\text{expr}_1$ as a nonnegative combination of products of $\left\{P_{s}^{(N - |\kk|, -\frac{1}{2})}(x)\right\}_{s \in \bN}$, and the polynomial $\text{expr}_2$ as a nonnegative combination of products of $\left\{P_{s}^{(N - |\kk|+1, -\frac{1}{2})}(x)\right\}_{s \in \bN}$. This allows us to apply Gasper's theorem about nonnegative linearization of products of Jacobi polynomials.

\begin{proposition} \label{prop:J-DE-consequence}
    Let $\alpha \in \bC$ satisfy that $(\alpha + \frac{1}{2})^{(t)} \ne 0$ for every $t \in \bN$. Then, for every $g(x) \in \bC[x]$, we have
    \begin{align*}
        \lambda_0^{(\alpha,-\frac{3}{2})}\left((1-x^2)\frac{d^2}{dx^2} g(x) - \left(\alpha + \frac{3}{2} +\left(\alpha+\frac{1}{2}\right)x\right)\frac{d}{dx}g(x)\right) = 0
    \end{align*}
\end{proposition}

\begin{proof}
    Since $(\alpha -\frac{3}{2} + 2)^{(2D-1)} \ne 0$ for any $D \ge 1$, the Jacobi polynomials $\{P_{\ell}^{(\alpha,-\frac{3}{2})}\}_{\ell=0}^{D}$ form a basis for $\bC[x]_D$ by Remark~\ref{rem:J-basis}. For any polynomial $g(x) \in \bC[x]_D$, it has a unique expansion in $\{P_{\ell}^{(\alpha,-\frac{3}{2})}\}_{\ell=0}^D$ as
    \begin{align*}
        g(x) = \sum_{\ell=0}^{D} \lambda_{\ell}^{(\alpha,-\frac{3}{2})}(g)\cdot P_{\ell}^{(\alpha,-\frac{3}{2})}(x). 
    \end{align*}
    
    By Lemma~\ref{lem:J-DE}, for every $0 \le \ell \le D$ we have
    \begin{align*}
        &(1-x^2) \frac{d^2}{dx^2} P_{\ell}^{(\alpha,-\frac{3}{2})}(x) - \left( \alpha + \frac{3}{2} + \left(\alpha + \frac{1}{2}\right)x\right) \frac{d}{dx} P_{\ell}^{(\alpha,-\frac{3}{2})}(x)\\
        &\hspace{2.4in}= - \ell\left(\ell + \alpha - \frac{1}{2}\right)P_{\ell}^{(\alpha,-\frac{3}{2})}(x). \numberthis\label{eq:J-DE-lambda}
    \end{align*}
    Since $g(x) = \sum_{\ell=0}^{D} \lambda_{\ell}^{(\alpha,-\frac{3}{2})}(g)\cdot P_{\ell}^{(\alpha,-\frac{3}{2})}(x)$, multiplying \eqref{eq:J-DE-lambda} by $\lambda_{\ell}^{(\alpha,-\frac{3}{2})}(g)$ and summing over $0 \le \ell \le D$ gives
    \begin{align*}
        &(1-x^2) \frac{d^2}{dx^2} g(x) - \left( \alpha + \frac{3}{2} + \left(\alpha + \frac{1}{2}\right)x\right) \frac{d}{dx} g(x) = - \sum_{\ell=1}^{D}\ell\left(\ell + \alpha - \frac{1}{2}\right)\lambda_{\ell}^{(\alpha,-\frac{3}{2})}(g)\cdot P_{\ell}^{(\alpha,-\frac{3}{2})}(x).
    \end{align*}
    We thus conclude
    \begin{align*}
        &\lambda_0^{(\alpha,-\frac{3}{2})}\left((1-x^2) \frac{d^2}{dx^2} g(x) - \left( \alpha + \frac{3}{2} + \left(\alpha + \frac{1}{2}\right)x\right) \frac{d}{dx} g(x)\right)\\
        &= -\lambda_0^{(\alpha,-\frac{3}{2})}\left(\sum_{\ell=1}^{D}\ell\left(\ell + \alpha - \frac{1}{2}\right)\lambda_{\ell}^{(\alpha,-\frac{3}{2})}(g)\cdot P_{\ell}^{(\alpha,-\frac{3}{2})}(x)\right)\\
        &= 0.
    \end{align*}
\end{proof}

\begin{proposition}\label{prop:one-pm-x}
    Let $\alpha \in \bC$ satisfy that $(\alpha + \frac{1}{2})^{(t)} \ne 0$ for any $t \in \bN$. For every $h(x) \in \bC[x]$, the following hold.

    \begin{enumerate}[label=(\roman*)]
        \item $\lambda_0^{(\alpha, -\frac{3}{2})}((1+x)h(x)) = -\frac{1}{\alpha + \frac{1}{2}}\lambda_0^{(\alpha, -\frac{1}{2})}(h(x))$.
        \item $\lambda_0^{(\alpha, -\frac{1}{2})}((1-x)h(x)) = \frac{2(\alpha + 1)}{\alpha + \frac{3}{2}} \lambda_0^{(\alpha+1, -\frac{1}{2})} \left(h(x)\right)$.
        \item $\lambda_0^{(\alpha, -\frac{3}{2})}((1-x^2)h(x)) = -\frac{2(\alpha+1)}{(\alpha + \frac{1}{2})(\alpha + \frac{3}{2})} \lambda_0^{(\alpha+1, -\frac{1}{2})}(h(x))$.
    \end{enumerate}
    
\end{proposition}

\begin{proof}
    (iii) follows from composing (ii) and (i). Since $\left\{\left(\frac{x-1}{2}\right)^\ell\right\}_{\ell \in \bN}$ is a basis for $\bC[x]$, by linearity it suffices to prove (i) and (ii) for $h(x) = \left(\frac{x-1}{2}\right)^\ell$ for every $\ell \in \bN$.
    By Lemma~\ref{lem:J-inversion}, for $t \in \bN$, we have
    \begin{align*}
        \lambda_0^{(\alpha, -\frac{3}{2})}\left(\left(\frac{x-1}{2}\right)^t\right) &= (-1)^{t} \frac{(\alpha+1)^{(t)}}{(\alpha + \frac{1}{2})^{(t)}},\\
        \lambda_0^{(\alpha, -\frac{1}{2})}\left(\left(\frac{x-1}{2}\right)^t\right) &= (-1)^{t} \frac{(\alpha+1)^{(t)}}{(\alpha + \frac{3}{2})^{(t)}},\\
        \lambda_0^{(\alpha+1, -\frac{1}{2})}\left(\left(\frac{x-1}{2}\right)^t\right) &= (-1)^{t} \frac{(\alpha+2)^{(t)}}{(\alpha + \frac{5}{2})^{(t)}}.
    \end{align*}
    We may then verify (i)
    \begin{align*}
        \lambda_0^{(\alpha, -\frac{3}{2})}\left((1+x)\left(\frac{x-1}{2}\right)^\ell\right) &= 2\lambda_0^{(\alpha, -\frac{3}{2})}\left(\left(\frac{x-1}{2}\right)^{\ell+1}\right) + 2\lambda_0^{(\alpha, -\frac{3}{2})}\left(\left(\frac{x-1}{2}\right)^{\ell}\right)\\
        &= 2\left((-1)^{\ell+1} \frac{(\alpha+1)^{(\ell+1)}}{(\alpha + \frac{1}{2})^{(\ell+1)}} + (-1)^{\ell} \frac{(\alpha+1)^{(\ell)}}{(\alpha + \frac{1}{2})^{(\ell)}}\right)\\
        &= (-1)^{\ell} \frac{(\alpha+1)^{(\ell)}}{(\alpha + \frac{3}{2})^{(\ell)}} \left(-2 \frac{\alpha + \ell + 1}{\alpha + \frac{1}{2}} + 2\frac{\alpha + \ell + \frac{1}{2}}{\alpha+\frac{1}{2}}\right)\\
        &= -\frac{1}{\alpha + \frac{1}{2}} \cdot (-1)^{\ell} \frac{(\alpha+1)^{(\ell)}}{(\alpha + \frac{3}{2})^{(\ell)}}\\
        &= -\frac{1}{\alpha + \frac{1}{2}}\lambda_0^{(\alpha, -\frac{1}{2})}\left(\left(\frac{x-1}{2}\right)^\ell\right),
    \end{align*}
    and (ii)
    \begin{align*}
        \lambda_0^{(\alpha, -\frac{1}{2})}\left((1-x)\left(\frac{x-1}{2}\right)^{\ell}\right) &= -2\lambda_0^{(\alpha, -\frac{1}{2})}\left(\left(\frac{x-1}{2}\right)^{\ell + 1}\right)\\
        &= -2 \cdot (-1)^{\ell + 1} \frac{(\alpha + 1)^{(\ell + 1)}}{(\alpha + \frac{3}{2})^{(\ell + 1)}}\\
        &= \frac{2(\alpha + 1)}{\alpha + \frac{3}{2}} \cdot (-1)^{\ell} \frac{(\alpha + 2)^{(\ell)}}{(\alpha + \frac{5}{2})^{(\ell)}}\\
        &= \frac{2(\alpha + 1)}{\alpha + \frac{3}{2}} \lambda_0^{(\alpha + 1, -\frac{1}{2})}\left(\left(\frac{x-1}{2}\right)^{\ell}\right).
    \end{align*}
\end{proof}

\subsection{Assembling the Proof of Theorem~\ref{thm:C-nonnegative}}

Now we are ready to prove the nonnegativity of $C_{N,\nn,\kk}$ for $\kk \in \calK_{N,\nn} \setminus \{\zzero\}$.

Recall $f_{N,\nn,\kk}(x) = \prod_{j=1}^d P_{k_j}^{(n_j -2k_j + 1, - \frac{3}{2})}(x)$. If we denote $R_i(x) \colonequals \prod_{j\ne i} P_{k_j}^{(n_j -2k_j + 1, - \frac{3}{2})}(x)$ for $1 \le i \le d$ and $R_{i_1,i_2}(x) \colonequals \prod_{j\not\in \{i_1,i_2\}} P_{k_j}^{(n_j -2k_j + 1, - \frac{3}{2})}(x)$ for $1\le i_1 <i_2 \le d$, then
    \begin{align*}
        &(1-x^2)\cdot\frac{d^2}{dx^2} f_{N,\nn,\kk}(x) - \left(N-|\kk| + \frac{3}{2} + \left(N-|\kk| + \frac{1}{2}\right)\right)x \cdot \frac{d}{dx}f_{N,\nn,\kk}(x)\\
        &= (1-x^2)  \sum_{i=1}^d R_i(x)\left(\frac{d^2}{dx^2} P_{k_i}^{(n_i -2k_i + 1, - \frac{3}{2})}(x)\right)\\
        &\hspace{0.4in} + 2(1-x^2) \sum_{1\le i_1 < i_2 \le d} R_{i_1,i_2}(x)\left(\frac{d}{dx} P_{k_{i_1}}^{(n_{i_1} -2k_{i_1} + 1, - \frac{3}{2})}(x)\right)\left(\frac{d}{dx} P_{k_{i_2}}^{(n_{i_2} -2k_{i_2} + 1, - \frac{3}{2})}(x)\right)\\
        &\hspace{0.4in} -\left(N-|\kk| + \frac{3}{2} + \left(N-|\kk| + \frac{1}{2}\right)x\right) \sum_{i=1}^d R_i(x)\left(\frac{d}{dx} P_{k_i}^{(n_i -2k_i + 1, - \frac{3}{2})}(x)\right). \numberthis\label{eq:DE-f}
    \end{align*}
    By Lemma~\ref{lem:J-DE}, for every $1\le i \le d$, we have
    \begin{align*}
        &(1-x^2) \frac{d^2}{dx^2} P_{k_i}^{(n_i -2k_i + 1, - \frac{3}{2})}(x) - \left(N - |\kk| + \frac{3}{2} + \left(N - |\kk| + \frac{1}{2}\right)x\right) \frac{d}{dx} P_{k_i}^{(n_i -2k_i + 1, - \frac{3}{2})}(x)\\
        &\hspace{0.2in} = (n_i - 2k_i + 1 - N + |\kk|)(1+x)\frac{d}{dx} P_{k_i}^{(n_i -2k_i + 1, - \frac{3}{2})}(x) -k_i\left(n_i -k_i + \frac{1}{2}\right) P_{k_i}^{(n_i -2k_i + 1, - \frac{3}{2})}(x). \numberthis\label{eq:DE-P}
    \end{align*}
    Applying the identity \eqref{eq:DE-P} to every $1 \le i \le d$ in \eqref{eq:DE-f}, we get
    \begin{align*}
        &(1-x^2)\cdot\frac{d^2}{dx^2} f_{N,\nn,\kk}(x) - \left(N-|\kk| + \frac{3}{2} + \left(N-|\kk| + \frac{1}{2}\right)\right)x \cdot \frac{d}{dx}f_{N,\nn,\kk}(x)\\
        &= \sum_{i=1}^d R_i(x) (n_i - 2k_i + 1 - N + |\kk|)(1+x) \frac{d}{dx} P_{k_i}^{(n_i -2k_i + 1, - \frac{3}{2})}(x)   \\
        &\hspace{0.4in} - \sum_{i=1}^d k_i\left(n_i - k_i + \frac{1}{2}\right) R_i(x) P_{k_i}^{(n_i -2k_i + 1, - \frac{3}{2})}(x)\\
        &\hspace{0.4in} + 2(1-x^2) \sum_{1\le i_1 < i_2 \le d} R_{i_1,i_2}(x)\left(\frac{d}{dx} P_{k_{i_1}}^{(n_{i_1} -2k_{i_1} + 1, - \frac{3}{2})}(x)\right)\left(\frac{d}{dx} P_{k_{i_2}}^{(n_{i_2} -2k_{i_2} + 1, - \frac{3}{2})}(x)\right)\\
        &= - \sum_{i=1}^d k_i\left(n_i - k_i + \frac{1}{2}\right) f_{N,\nn,\kk}(x)\\
        &\hspace{0.4in}+ \sum_{i=1}^d R_i(x) (n_i - 2k_i + 1 - N + |\kk|)(1+x) \frac{d}{dx} P_{k_i}^{(n_i -2k_i + 1, - \frac{3}{2})}(x)   \\
        &\hspace{0.4in} + 2(1-x^2) \sum_{1\le i_1 < i_2 \le d} R_{i_1,i_2}(x)\left(\frac{d}{dx} P_{k_{i_1}}^{(n_{i_1} -2k_{i_1} + 1, - \frac{3}{2})}(x)\right)\left(\frac{d}{dx} P_{k_{i_2}}^{(n_{i_2} -2k_{i_2} + 1, - \frac{3}{2})}(x)\right).
    \end{align*}

    Rearranging the equation and taking the coefficient of $P_0^{(N-|\kk|, -\frac{3}{2})}$, we get
    \begin{align*}
        &\sum_{i=1}^d k_i\left(n_i - k_i + \frac{1}{2}\right)\lambda_0^{(N-|\kk|, -\frac{3}{2})}(f_{N,\nn,\kk})\\
        &= -\lambda_0^{(N-|\kk|, -\frac{3}{2})}\left((1-x^2)\cdot\frac{d^2}{dx^2} f_{N,\nn,\kk}(x) - \left(N-|\kk| + \frac{3}{2} + \left(N-|\kk| + \frac{1}{2}\right)\right)x \cdot \frac{d}{dx}f_{N,\nn,\kk}(x)\right)\\
        &\hspace{0.4in} + \lambda_0^{(N-|\kk|, -\frac{3}{2})} \left((1+x)\sum_{i=1}^d (n_i -2k_i + 1 - N + |\kk|) R_i(x) \frac{d}{dx} P_{k_i}^{(n_i -2k_i + 1, - \frac{3}{2})}(x)\right)\\
        &\hspace{0.4in} +2\lambda_0^{(N-|\kk|, -\frac{3}{2})}\left((1-x^2)\sum_{1\le i_1 < i_2 \le d} R_{i_1,i_2}(x)\left(\frac{d}{dx} P_{k_{i_1}}^{(n_{i_1} -2k_{i_1} + 1, - \frac{3}{2})}(x)\right)\left(\frac{d}{dx} P_{k_{i_2}}^{(n_{i_2} -2k_{i_2} + 1, - \frac{3}{2})}(x)\right)\right)
        \intertext{Note that the first term vanishes by Proposition~\ref{prop:J-DE-consequence}. Applying (i) and (iii) of Proposition~\ref{prop:one-pm-x} to the second and the third term, we get}
        &= T_1 + T_2, \numberthis \label{eq:f-change-basis}
    \end{align*}
    where we write
    \begin{align*}
        T_1 &\colonequals -\frac{1}{N-|\kk| + \frac{1}{2}} \lambda_0^{(N-|\kk|,-\frac{1}{2})}\left(\sum_{i=1}^d (n_i -2k_i + 1 - N + |\kk|) R_i(x) \frac{d}{dx} P_{k_i}^{(n_i -2k_i + 1, - \frac{3}{2})}(x)\right), \numberthis \label{eq:def-T-1}\\
        T_2 &\colonequals -\frac{4(N-|\kk|+1)}{(N-|\kk| + \frac{1}{2})(N-|\kk| + \frac{3}{2})} \lambda_0^{(N-|\kk|+1, -\frac{1}{2})}\Bigg(\sum_{1\le i_1 < i_2 \le d} R_{i_1,i_2}(x)\\
        &\hspace{1.5in}\cdot\left(\frac{d}{dx} P_{k_{i_1}}^{(n_{i_1} -2k_{i_1} + 1, - \frac{3}{2})}(x)\right)\left(\frac{d}{dx} P_{k_{i_2}}^{(n_{i_2} -2k_{i_2} + 1, - \frac{3}{2})}(x)\right)\Bigg). \numberthis \label{eq:def-T-2}
    \end{align*}
    Next we show $T_1 \le 0$ and $T_2 \le 0$. 
    
    Since $\kk \in \calK_{N,\nn} \setminus \{\zzero\}$, it holds that $|\kk| \le N$ and for $1\le i \le d$,
    \begin{align*}
        0 \le 2k_i \le n_i \qquad \text{ and } \qquad N - |\kk| \le n_i - 2k_i. 
    \end{align*}
    Recall that we set $P_{-1}^{(\alpha,\beta)}(x) \colonequals 0$ for convenience. By Lemma~\ref{lem:J-recurrence} and Lemma~\ref{lem:J-derivative}, for $1 \le i \le d$, we have
    \begin{align}
        P_{k_i}^{(n_i - 2k_i + 1, -\frac{3}{2})}(x) &= \frac{n_i - k_i + \frac{1}{2}}{n_i + \frac{1}{2}} P_{k_i}^{(n_i - 2k_i + 1, -\frac{1}{2})}(x) + \frac{n_i - k_i + 1}{n_i + \frac{1}{2}} P_{k_i-1}^{(n_i - 2k_i + 1, -\frac{1}{2})}(x),\label{eq:J-identity-1}\\
        \frac{d}{dx}P_{k_i}^{(n_i - 2k_i + 1, -\frac{3}{2})}(x) &= \frac{n_i - k_i + \frac{1}{2}}{2}P_{k_i-1}^{(n_i - 2k_i + 2, -\frac{1}{2})}(x),\label{eq:J-identity-2}
    \end{align}
    which expresses $P_{k_i}^{(n_i-2k_i + 1, -\frac{3}{2})}$ as a nonnegative combination of $\left\{P_{\ell}^{(n_i - 2k_i+1, -\frac{1}{2})}(x)\right\}_{\ell \in \bN}$, and its derivative as a nonnegative combination of $\left\{P_{\ell}^{(n_i - 2k_i+2, -\frac{1}{2})}(x)\right\}_{\ell \in \bN}$. 
    
    For any $\alpha,\gamma \in \bN$ that satisfies $\gamma \ge \alpha$, by Lemma~\ref{lem:J-connection}, each Jacobi polynomial $P_{\ell}^{(\gamma, -\frac{1}{2})}(x)$ can be expanded as
    \begin{align*}
        &P_{\ell}^{(\gamma, -\frac{1}{2})}(x) = \sum_{s=0}^{\ell} C_s(\ell,\alpha,-1/2,\gamma) P_s^{(\alpha, -\frac{1}{2})}(x),\\
        &\hspace{-0.65in}\text{where } C_s(\ell,\alpha,-1/2,\gamma)= \frac{(s+\frac{1}{2})^{(\ell-s)}(\ell+\gamma+\frac{1}{2})^{(s)}}{(\alpha+s+\frac{1}{2})^{(s)}(\alpha+2s+\frac{3}{2})^{(\ell-s)}} \cdot\frac{(\gamma - \alpha)^{(\ell-s)}}{(\ell-s)!} \ge 0 \text{ for } 0 \le s \le \ell,
    \end{align*}
    which is a nonnegative combination of $\left\{P_s^{(\alpha, -\frac{1}{2})}(x)\right\}_{s \in \bN}$. Since for $1\le i \le d$, we have \[n_i -2k_i + 2 \ge n_i - 2k_i + 1 \ge N - |\kk| + 1 \ge N - |\kk|,\]
    each Jacobi polynomial among $\left\{P_{\ell}^{(n_i - 2k_i+1, -\frac{1}{2})}(x)\right\}_{\ell \in \bN}$ and $\left\{P_{\ell}^{(n_i - 2k_i+2, -\frac{1}{2})}(x)\right\}_{\ell \in \bN}$ has an expansion with nonnegative coefficients in $\left\{P_{s}^{(N - |\kk| + 1, -\frac{1}{2})}(x)\right\}_{s \in \bN}$ or $\left\{P_{s}^{(N - |\kk|, -\frac{1}{2})}(x)\right\}_{s \in \bN}$. Combining with \eqref{eq:J-identity-1} and \eqref{eq:J-identity-2}, we conclude that for $1\le i \le d$, both
    \begin{align*}
        P_{k_i}^{(n_i - 2k_i + 1, -\frac{3}{2})}(x) \qquad \text{ and } \qquad \frac{d}{dx}P_{k_i}^{(n_i - 2k_i + 1, -\frac{3}{2})}(x)
    \end{align*}
    have nonnegative expansions in $\left\{P_{s}^{(N - |\kk| + 1, -\frac{1}{2})}(x)\right\}_{s \in \bN}$ and $\left\{P_{s}^{(N - |\kk|, -\frac{1}{2})}(x)\right\}_{s \in \bN}$.

    By substituting $P_{k_i}^{(n_i - 2k_i + 1, -\frac{3}{2})}(x)$ and their derivatives with their nonnegative expansions in $\left\{P_{s}^{(N - |\kk|, -\frac{1}{2})}(x)\right\}_{s \in \bN}$, we may rewrite
    \begin{align*}
        &\sum_{i=1}^d (n_i -2k_i + 1 - N + |\kk|) R_i(x) \frac{d}{dx} P_{k_i}^{(n_i -2k_i + 1, - \frac{3}{2})}(x)\\
        &= \sum_{i=1}^d (n_i -2k_i + 1 - N + |\kk|) \frac{d}{dx} P_{k_i}^{(n_i -2k_i + 1, - \frac{3}{2})}(x)\prod_{j\ne i} P_{k_j}^{(n_j -2k_j + 1, - \frac{3}{2})}(x) 
    \end{align*}
    as a nonnegative combination of products of polynomials in $\left\{P_{s}^{(N - |\kk|, -\frac{1}{2})}(x)\right\}_{s \in \bN}$, as $n_i -2k_i + 1 \ge N - |\kk|$ for $1\le i \le d$. By Theorem~\ref{thm:gasper}, any nonnegative combination of products of $\left\{P_{s}^{(N - |\kk|, -\frac{1}{2})}(x)\right\}_{s \in \bN}$ can be linearized as a linear combination of $\left\{P_{s}^{(N - |\kk|, -\frac{1}{2})}(x)\right\}_{s \in \bN}$ with nonnegative coefficients. Plugging the nonnegative expansion back to \eqref{eq:def-T-1}, we conclude
    \begin{align*}
        T_1 &= -\frac{1}{N-|\kk| + \frac{1}{2}} \lambda_0^{(N-|\kk|,-\frac{1}{2})}\left(\sum_{i=1}^d (n_i -2k_i + 1 - N + |\kk|) R_i(x) \frac{d}{dx} P_{k_i}^{(n_i -2k_i + 1, - \frac{3}{2})}(x)\right) \le 0.
    \end{align*}
    
    Similarly, by substituting $P_{k_i}^{(n_i - 2k_i + 1, -\frac{3}{2})}(x)$ and their derivatives with their nonnegative expansions in $\left\{P_{s}^{(N - |\kk| +1, -\frac{1}{2})}(x)\right\}_{s \in \bN}$, we may rewrite
    \begin{align*}
        &\sum_{1\le i_1 < i_2 \le d} R_{i_1,i_2}(x) \left(\frac{d}{dx} P_{k_{i_1}}^{(n_{i_1} -2k_{i_1} + 1, - \frac{3}{2})}(x)\right)\left(\frac{d}{dx} P_{k_{i_2}}^{(n_{i_2} -2k_{i_2} + 1, - \frac{3}{2})}(x)\right)\\
        &= \sum_{1\le i_1 < i_2 \le d} \left(\frac{d}{dx} P_{k_{i_1}}^{(n_{i_1} -2k_{i_1} + 1, - \frac{3}{2})}(x)\right)\left(\frac{d}{dx} P_{k_{i_2}}^{(n_{i_2} -2k_{i_2} + 1, - \frac{3}{2})}(x)\right) \prod_{j\not\in \{i_1,i_2\}} P_{k_j}^{(n_j -2k_j + 1, - \frac{3}{2})}(x)
    \end{align*}
    as a nonnegative combination of products of polynomials in $\left\{P_{s}^{(N - |\kk|+1, -\frac{1}{2})}(x)\right\}_{s \in \bN}$. By Theorem~\ref{thm:gasper}, any nonnegative combination of products of $\left\{P_{s}^{(N - |\kk|+1, -\frac{1}{2})}(x)\right\}_{s \in \bN}$ can be linearized as a linear combination of $\left\{P_{s}^{(N - |\kk|+1, -\frac{1}{2})}(x)\right\}_{s \in \bN}$ with nonnegative coefficients. Plugging the nonnegative expansion back to \eqref{eq:def-T-2}, we conclude
    \begin{align*}
        T_2 &= -\frac{4(N-|\kk|+1)}{(N-|\kk| + \frac{1}{2})(N-|\kk| + \frac{3}{2})} \lambda_0^{(N-|\kk|+1, -\frac{1}{2})}\Bigg(\sum_{1\le i_1 < i_2 \le d} R_{i_1,i_2}(x)\\
        &\hspace{1.5in}\cdot\left(\frac{d}{dx} P_{k_{i_1}}^{(n_{i_1} -2k_{i_1} + 1, - \frac{3}{2})}(x)\right)\left(\frac{d}{dx} P_{k_{i_2}}^{(n_{i_2} -2k_{i_2} + 1, - \frac{3}{2})}(x)\right)\Bigg) \le 0.
    \end{align*}

    Since $T_1, T_2$ are nonpositive, by \eqref{eq:f-change-basis},
    \begin{align*}
        \sum_{i=1}^d k_i\left(n_i - k_i + \frac{1}{2}\right)\lambda_0^{(N-|\kk|, -\frac{3}{2})}(f_{N,\nn,\kk}) &= T_1 + T_2 \le 0,\\
        \lambda_0^{(N-|\kk|, -\frac{3}{2})}(f_{N,\nn,\kk}) &\le 0,
    \end{align*}
    where we used that $\sum_{i=1}^d k_i\left(n_i - k_i + \frac{1}{2}\right) > 0$ as $\kk \ne \zzero$ and $2\kk \le \nn$.

    By Proposition~\ref{prop:C-lambda}, we conclude
    \begin{align*}
        C_{N,\nn,\kk} = - \frac{(2N)!}{(2N-2|\kk|)!} \cdot \frac{\kk!(\nn-2\kk)!(\nn-2\kk+\oone)!(2\nn-2\kk)!}{(2\nn)!(\nn-\kk)!(\nn-\kk+\oone)!} \lambda_0^{(N-|\kk|, -\frac{3}{2})}(f_{N,\nn,\kk}) \ge 0
    \end{align*}
    for $\kk \in \calK_{N,\nn} \setminus \{\zzero\}$, as desired.

}

\bibliographystyle{alpha}
\bibliography{main}

@article{MSS-2015-InterlacingFamiliesI,
    author  = {Marcus, Adam W. and Spielman, Daniel A. and Srivastava, Nikhil},
    title   = {Interlacing Families {I}: Bipartite {Ramanujan} graphs of all
               degrees},
    journal = {Annals of Mathematics},
    volume  = {182},
    number  = {1},
    pages   = {307--325},
    year    = {2015},
    doi     = {10.4007/annals.2015.182.1.7}
  }

@article{MSS-2015-InterlacingFamiliesII,
    author  = {Marcus, Adam W. and Spielman, Daniel A. and Srivastava, Nikhil},
    title   = {Interlacing Families {II}: Mixed characteristic polynomials
               and the {Kadison--Singer} problem},
    journal = {Annals of Mathematics},
    volume  = {182},
    number  = {1},
    pages   = {327--350},
    year    = {2015},
    doi     = {10.4007/annals.2015.182.1.8}
  }

@article{MSS-2018-InterlacingFamiliesIV,
    author  = {Marcus, Adam W. and Spielman, Daniel A. and Srivastava, Nikhil},
    title   = {Interlacing Families {IV}: Bipartite {Ramanujan} graphs of all
               sizes},
    journal = {SIAM Journal on Computing},
    volume  = {47},
    number  = {6},
    pages   = {2488--2509},
    year    = {2018},
    doi     = {10.1137/16M106176X}
  }

@article{MSS-2022-FiniteFreeConvolution,
    author        = {Marcus, Adam W. and Spielman, Daniel A. and
                     Srivastava, Nikhil},
    title         = {Finite free convolutions of polynomials},
    journal       = {Probability Theory and Related Fields},
    volume        = {182},
    number        = {3-4},
    pages         = {807--848},
    year          = {2022},
    doi           = {10.1007/s00440-021-01105-w},
    eprint        = {1504.00350},
    archivePrefix = {arXiv},
    primaryClass  = {math.CO}
  }

@article{Marcus-2021-PolynomialConvolutionsFiniteFreeProbability,
  title={Polynomial convolutions and (finite) free probability},
  author={Marcus, Adam W},
  journal={arXiv preprint arXiv:2108.07054},
  year={2021}
}

@article{AP-2018-CumulantsFiniteFreeConvolution,
    author        = {Arizmendi, Octavio and Perales, Daniel},
    title         = {Cumulants for finite free convolution},
    journal       = {Journal of Combinatorial Theory, Series A},
    volume        = {155},
    pages         = {244--266},
    year          = {2018},
    doi           = {10.1016/j.jcta.2017.11.012},
    eprint        = {1611.06598},
    archivePrefix = {arXiv},
    primaryClass  = {math.CO}
  }

@article{GM-2020-CrystallizationRandomMatrixOrbits,
    author        = {Gorin, Vadim and Marcus, Adam W.},
    title         = {Crystallization of random matrix orbits},
    journal       = {International Mathematics Research Notices},
    volume        = {2020},
    number        = {3},
    pages         = {883--913},
    year          = {2020},
    doi           = {10.1093/imrn/rny052},
    eprint        = {1706.07393},
    archivePrefix = {arXiv},
    primaryClass  = {math.PR}
  }

@article{AGVP-2023-FiniteFreeCumulants,
    author        = {Arizmendi, Octavio and Garza-Vargas, Jorge and
                     Perales, Daniel},
    title         = {Finite free cumulants: Multiplicative convolutions,
                     genus expansion and infinitesimal distributions},
    journal       = {Transactions of the American Mathematical Society},
    volume        = {376},
    number        = {6},
    pages         = {4383--4420},
    year          = {2023},
    doi           = {10.1090/tran/8884},
    eprint        = {2108.08489},
    archivePrefix = {arXiv},
    primaryClass  = {math.CO}
  }

@article{MSS-2022-InterlacingFamiliesIII,
    author        = {Marcus, Adam W. and Spielman, Daniel A. and
                     Srivastava, Nikhil},
    title         = {Interlacing Families {III}: Sharper restricted
                     invertibility estimates},
    journal       = {Israel Journal of Mathematics},
    volume        = {247},
    number        = {2},
    pages         = {519--546},
    year          = {2022},
    doi           = {10.1007/s11856-021-2277-z},
    eprint        = {1712.07766},
    archivePrefix = {arXiv},
    primaryClass  = {math.FA}
  }

@article{Srivastava-2024-RamanujanSurvey,
  author={Srivastava, Nikhil},
  title={Ramanujan Graphs and Interlacing Families},
  journal={arXiv preprint arXiv:2412.20721},
  year={2024},
  doi={10.48550/arxiv.2412.20721},
  eprint={2412.20721},
  eprinttype={arXiv}
}

@article{Reznick-1996-HomogeneousPolynomial,
  author={Reznick, Bruce},
  title={Homogeneous polynomial solutions to constant coefficient {PDE}'s},
  journal={Advances in Mathematics},
  volume={117},
  number={2},
  pages={179--192},
  year={1996},
  doi={10.1006/aima.1996.0007}
}

@article{kunisky2026inequalities,
  title={Inequalities for rank-two permanents and finite free convolutions},
  author={Kunisky, Dmitriy and Spielman, Daniel A and Yu, Xifan},
  journal={arXiv preprint arXiv:2608.28520},
  year={2026}
}

@article{koepf1998representations,
  title={Representations of orthogonal polynomials},
  author={Koepf, Wolfram and Schmersau, Dieter},
  journal={Journal of Computational and Applied Mathematics},
  volume={90},
  number={1},
  pages={57--94},
  year={1998},
  publisher={Elsevier}
}

@article{gasper1970linearization,
  title={Linearization of the product of Jacobi polynomials. I},
  author={Gasper, George},
  journal={Canadian Journal of Mathematics},
  volume={22},
  number={1},
  pages={171--175},
  year={1970},
  publisher={Cambridge University Press}
}

@book{andrews1999special,
  title={Special functions},
  author={Andrews, George E and Askey, Richard and Roy, Ranjan},
  number={71},
  year={1999},
  publisher={Cambridge university press}
}

@inproceedings{cohen2016ramanujan,
  title={Ramanujan graphs in polynomial time},
  author={Cohen, Michael B},
  booktitle={2016 IEEE 57th Annual Symposium on Foundations of Computer Science (FOCS)},
  pages={276--281},
  year={2016},
  organization={IEEE}
}

@article{gribinski2021existence,
  title={Existence and polynomial time construction of biregular, bipartite Ramanujan graphs of all degrees},
  author={Gribinski, Aurelien and Marcus, Adam W},
  journal={arXiv preprint arXiv:2108.02534},
  year={2021}
}

@article{arizmendi2026free,
  title={Free probability via entropic optimal transport},
  author={Arizmendi, Octavio and Johnston, Samuel GG},
  journal={Inventiones mathematicae},
  pages={1--54},
  year={2026},
  publisher={Springer}
}

\end{document}